\documentclass[11pt]{amsart}
\usepackage[letterpaper,margin=1.2in]{geometry}
\usepackage[utf8]{inputenc}
\usepackage[T1]{fontenc}
\usepackage{lmodern}
\usepackage{amsmath,amssymb,amsthm,mathtools,mathrsfs}
\usepackage{enumitem}
\usepackage{tikz}
\usetikzlibrary{arrows.meta,positioning}
\usepackage[colorlinks=true,linkcolor=blue!50!black,citecolor=blue!50!black,urlcolor=blue!50!black]{hyperref}

\numberwithin{equation}{section}
\newtheorem{theorem}{Theorem}[section]
\newtheorem{lemma}[theorem]{Lemma}
\newtheorem{proposition}[theorem]{Proposition}
\newtheorem{corollary}[theorem]{Corollary}
\theoremstyle{definition}

\theoremstyle{remark}
\newtheorem{remark}[theorem]{Remark}

\newcommand{\ddc}{dd^c}
\newcommand{\Ric}{\operatorname{Ric}}
\newcommand{\tr}{\operatorname{tr}}
\newcommand{\MA}{\operatorname{MA}}
\newcommand{\Hess}{\operatorname{Hess}}
\newcommand{\Capa}{\operatorname{Cap}}
\newcommand{\Supp}{\operatorname{Supp}}
\newcommand{\diam}{\operatorname{diam}}

\newcommand{\ord}{\operatorname{ord}}
\newcommand{\Lip}{\operatorname{Lip}}
\newcommand{\Nklt}{\operatorname{Nklt}}
\newcommand{\RCD}{\mathrm{RCD}}
\newcommand{\BE}{\mathrm{BE}}
\newcommand{\reg}{\mathrm{reg}}
\newcommand{\klt}{\mathrm{klt}}
\newcommand{\FS}{\mathrm{FS}}
\newcommand{\Xo}{X^{\circ}}
\newcommand{\Xk}{X^{\klt}}
\newcommand{\Xh}{\widehat X}
\newcommand{\XG}{X^{\circ}_{\Gamma}}
\newcommand{\cZ}{\mathcal Z}
\newcommand{\cE}{\mathcal E}
\newcommand{\cH}{\mathcal H}
\newcommand{\cR}{\mathcal R}
\newcommand{\bR}{\mathbb R}
\newcommand{\bC}{\mathbb C}

\newcommand{\bQ}{\mathbb Q}
\newcommand{\psiS}{\psi_{\Sigma}}
\newcommand{\avint}{\mathop{\,\rlap{$-$}\!\!\int}\nolimits}

\begin{document}

\title[Twisted KE metrics and orbifold fundamental groups]{Twisted K\"ahler--Einstein metrics and orbifold fundamental groups for log canonical pairs}

\author{Xin Fu}
\address{School of Science, Institute for Theoretical Sciences,
Westlake University, Hangzhou 310030, China}
\email{fuxin54@westlake.edu.cn}
\thanks{Xin Fu is supported by National Key R\&D Program of China
2024YFA1014800 and NSFC No.~12401073.}
\author{Jian Song}
\address{Department of Mathematics, Rutgers University,
Piscataway, NJ 08854, USA}
\email{jiansong@math.rutgers.edu}
\thanks{ Jian Song is supported in part by the National Science Foundation grants DMS-2203607 and DMS-
2505575.}

\begin{abstract}
Let $(X,\Delta)$ be a projective log canonical pair and let $\omega$ be the unique twisted
K\"ahler-Einstein current in an ample class, with twisting current $\xi+[\Delta]$, where $\xi\in [\omega]-[K_X+\Delta]$ is smooth and semipositive. We show that the metric
completion of the regular locus is a complete noncollapsed $\RCD(-1,2n)$ space homeomorphic to the klt locus of
$(X,\Delta)$. 
We then lift the metric to the
regular cover of $X_{\reg}\setminus\Supp\Delta$ associated with the orbifold fundamental group $\Gamma$
of the pair, and prove that its metric completion is again a complete non-collapsed $\RCD(-1,2n)$ space on which $\Gamma$
acts properly by isometries. As an application, we prove that when $-(K_X+\Delta)$ is nef,  $\Gamma$ is virtually nilpotent.
\end{abstract}

\maketitle

\setcounter{tocdepth}{1}
\tableofcontents

\section{Introduction}

Let $(X,\Delta)$ be a  normal projective log canonical pair of dimension $n\ge1$. Here $\Delta$
is an effective $\bR$-divisor, $K_X+\Delta$ is $\bR$-Cartier, and we write
\begin{equation}\label{eq:Delta}
\Delta=D+B,\qquad D=\lfloor\Delta\rfloor,\qquad B=\sum_i b_iB_i,\quad 0<b_i<1 .
\end{equation}
We use the standard definition of log canonical pair in K\'ollar-Mori \cite[Definition 2.34]{KM98}. Let $\Sigma=\Nklt(X,\Delta)$ be the non-klt locus and set
\[
\Xk=X\setminus\Sigma,\qquad \Xo=X_{\reg}\setminus\Supp\Delta .
\]
Then $\Xo\subset\Xk$, and the set $\Sigma$ contains $\Supp D$ and the non-klt locus of $X$.

\subsection{The metric completion}
Fix an ample class in $NS(X)_{\bR}$ and a smooth K\"ahler form $\theta$ representing it, and let $\xi\ge0$
be a smooth closed semipositive $(1,1)$-form with $[\xi]=[\theta]-c_1(K_X+\Delta)$. Here smooth forms on
$X$ are understood in local ambient embeddings. Let $\Omega$ be the adapted measure of
$(X,\Delta)$ with log canonical curvature $\theta-\xi$ (see \S\ref{ss:conv}). By Berman--Guenancia
\cite{BG14} there is a unique full-mass solution $\omega=\theta+\ddc\varphi$,
$\varphi\in\cE^1(X,\theta)$, of
\begin{equation}\label{eq:KE}
\MA_\theta(\varphi)=\langle\omega^n\rangle=e^{\varphi}\,\Omega,\qquad
\Ric(\omega)=-\omega+\xi+[\Delta].
\end{equation}
The current $\omega$ is smooth and K\"ahler on $\Xo$. We write $$(\Xh,d, \mu)$$ for the completion of the
intrinsic path metric of $(\Xo,\omega)$ equipped with the volume measure $\mu$ as the trivial extension of $\omega^n/n!$.

\begin{theorem}\label{thm:A}
The space $(\Xh,d,\mu)$ is a complete noncollapsed $\RCD(-1,2n)$ space. The inclusion of $\Xo$ extends
uniquely to a homeomorphism
\[
\Phi\colon\Xh\longrightarrow\Xk.
\]
In particular, for any fixed point $p\in \Xo$ and any sequence $q_j\in\Xo \rightarrow q\in \Sigma$, we have
$$\lim_{j\rightarrow \infty} d(p, q_j) = \infty.$$ 
\end{theorem}

When $X$ is smooth and $\Delta$ has simple normal crossings, the corresponding metric geometry is
described by K\"ahler metrics with mixed cone and cusp singularities \cite{Kobayashi,TianYau,GW16}.
The new feature and difficulty of Theorem~\ref{thm:A} is therefore the treatment of singularities.
When the singular metric is smoothable, Cheeger--Colding theory \cite{CC97} and Tian's partial
$C^0$ estimate \cite{Tia,DS} provide powerful tools for geometric analysis on singular spaces. With the theory of Ricci limit space, if $X$ is the central fiber of stable degenerations of  canonical models,  Song \cite{So17} identified the metric limit of the nearby K\"ahler--Einstein
metrics with the complement of the non-log-terminal locus and showed that the non-klt locus lies
at infinite distance \cite{So17,SSW20}, see also \cite{DFS23} for the case of a local isolated singularity.

In this paper, we extend the geometric description in \cite{So17,SSW20} to singular log canonical
pairs. Our approach still relies on approximation, replacing genuine smoothing with the compact K\"ahler
$\RCD$ theory on klt varieties developed by Sz\'ekelyhidi \cite{Sz25,Sz24} and Guo--Song--Sturm \cite[Theorem 1.1]{GSS26}. We also refer the reader to important progress in this direction \cite{FGS25,CCHSTT25,GPSS23,GPSS24,GS25}.

Our second theorem applies Theorem~\ref{thm:A} to the orbifold fundamental groups of log
Calabi--Yau spaces. We first introduce the necessary notation.
\subsection{The orbifold cover}
 . We call
$m_i=\lfloor(1-b_i)^{-1}\rfloor$ the standard choice for all positive integers $m_i$ with $m_i(1-b_i)\le1$. Fix a base point $x_*\in\Xo$. A \emph{meridian}
around $B_i$ is defined as follows. Choose a smooth point $q_i$ of $B_i$ lying in
$X_{\reg}$ and on no other component of $\Delta$, and a small embedded complex disc
$T_i$ transverse to $B_i$ at $q_i$. Its boundary is a loop
$\lambda_i\subset\Xo$. If $\alpha_i$ is a path in $\Xo$ from $x_*$ to
$\lambda_i(0)$, the corresponding \emph{based meridian} is the class
\[
\gamma_i=[\alpha_i*\lambda_i*\alpha_i^{-1}]\in\pi_1(\Xo,x_*).
\]
We usually suppress the basepoint $x_*$, since its choice does not affect the arguments. Put
\begin{equation}\label{eq:Gamma}
\Gamma=\Gamma(X,\Delta)=\pi_1(\Xo)\big/\langle\langle\gamma_i^{m_i}\rangle\rangle,\qquad
p^{\circ}\colon\XG\longrightarrow\Xo ,
\end{equation}
where $p^{\circ}$ is the cover associated with the kernel of the quotient map
$\pi_1(X^\circ)\rightarrow \Gamma.$
Meridians around $D$ have no imposed finite order. For the standard choice of $m_i$, this is the
orbifold fundamental group of $X_{\reg}\setminus\Supp D$ with the standard approximation
$\sum_i(1-1/m_i)B_i$ of the given boundary.

\begin{theorem}\label{thm:B}
Let $Y$ be the intrinsic metric completion of $\bigl(\XG,(p^{\circ})^{*}\omega\bigr)$, and extend its
Riemannian measure by zero. Then\nopagebreak[4]
\begin{enumerate}
\item $Y$ is a complete $\RCD(-1,2n)$ space. 
\item The metric topology of $Y$ agrees
with that of the normal analytic Grauert-Remmert extension $Y^{\mathrm{an}}$ of
$\XG$ over $\Xk$.
\item The action of $\Gamma$
extends to a proper isometric action on $Y$, with finite stabilizers. 
\end{enumerate}
 
\end{theorem}

The analytic extension $Y^{\mathrm{an}}$ is constructed in Lemma~\ref{lem:charts2}, which is a finite ramification over $X\setminus \Sigma$. Our argument builds on Fu--Guo--Song--Wang \cite[Theorem 6.1]{FGSW26b}, who considered a
projective klt Calabi--Yau variety with its Ricci-flat metric. They proved that the metric completion
of the universal cover of its regular locus is an $\RCD(0,2n)$ space carrying a natural complex
analytic structure. In the log canonical setting, the orbifold cover involves two types of boundary
geometry. Over the klt locus, the cover extends locally across boundary components with coefficients less
than $1$ as a finite holomorphic map, and the metric structures are locally compact downstairs and
upstairs. Along boundary components with coefficient $1$, Theorem~\ref{thm:A} places the boundary
at infinite distance downstairs, and the same behavior is expected upstairs.

Technically, we localize the argument of Fu-Guo-Song-Wang \cite{FGSW26b} to the finite charts of
Lemma~\ref{lem:charts2}. This produces a complete $\RCD$ space on which $\Gamma$ acts by isometries
and biholomorphisms over the klt locus of $X$. 

\subsection{Virtual nilpotence}
Our third theorem is an application, and also the motivation, of Theorem ~\ref{thm:B} to the orbifold fundamental group of log canonical pair with anti-nef canonical bundle. For a log Calabi-Yau pair, Collins-Guenancia \cite{CollinsGuenancia} uses the Tian-Yau \cite{TianYau} metric to study the fundamental group, our metric approach is different, and simple model is \cite{Paun97}. For a klt pair with anti-nef canonical bundle, Braun-Figueroa \cite{BF} prove, combining algebraic geometric techniques and the work of Fu-Gong-Song-Wang \cite{FGSW26b} on the fundamental groups of regular part of Calabi-Yau spaces,  that its orbifold fundamental group is virtually abelian, improving the virtually nilpotentness. We also refer the reader to the celebrated conjecture of Campana on fundamental groups of special varieties \cite{Cam04} and its recent progress \cite{CDDP}.

\begin{theorem}\label{thm:C}
Let $(X,\Delta)$ be a projective log canonical pair such that $-(K_X+\Delta)$ is nef. Then the group
$\Gamma(X,\Delta)$ in \eqref{eq:Gamma} contains a nilpotent subgroup of finite index.
\end{theorem}
The existence of a  nilpotent subgroup with finite index confirms \cite[Conjecture 2]{GLM}, but without bounding its index and rank by a dimensional constant.

For the proof, fix an ample class $[\theta_0]$. For $s>0$, the class $s[\theta_0]-c_1(K_X+\Delta)$ is
ample, so Theorems~\ref{thm:A} and~\ref{thm:B} apply to the twisted K\"ahler--Einstein metric $\omega_s$
in the class $s[\theta_0]$. The averaging argument of \cite{FGSW26a} produces generators of $\Gamma$
represented by loops of $\omega_s$-length $O(\sqrt s)$. Applying the Margulis lemma 
 to the completed
cover of Theorem~\ref{thm:B} then concludes the proof. We also remark that in the set-up of Theorem \ref{thm:C}, the conclusion cannot be improved to virtual abelianity by the example firstly observed in Cadorel-Deng-Yamanoi \cite[Example 4.27]{CDY}. 

\bigskip

\part{The twisted K\"ahler--Einstein current and its metric completion}\label{part:one}

\section{Preliminaries}\label{sec:prelim}

\subsection{Conventions}\label{ss:conv}
We fix some notations $d^c=(\sqrt{-1}/2)(\bar\partial-\partial)$, so $\ddc=\sqrt{-1}\partial\bar\partial$. For a K\"ahler
metric $g$, let $\mu_g=g^n/n!$ and let $\Delta_g=2\tr_g\ddc$ be the real Laplacian.

On a log resolution $\varrho\colon\widetilde X\to X$ of pair $(X,\Delta)$, isomorphic over $\Xo$, write
\begin{equation}\label{eq:adapted}
K_{\widetilde X}=\varrho^*(K_X+\Delta)+\sum_i a_iE_i,\qquad
\varrho^*\Omega=\prod_i|s_i|_{h_i}^{2a_i}\,\widetilde\Omega,
\end{equation}
 the $s_i$ are defining
sections of the $E_i$, the $h_i$ are smooth Hermitian metrics, and $\widetilde\Omega$ is a smooth
positive volume form. Log canonicity means $a_i\ge-1$, and $\Sigma$ is the image of the union of the
$E_i$ with $a_i=-1$. 

\subsection{Cut-off functions and capacity}
Let us start with an important cut-off function intensively used in the recent development of K\"ahler $\RCD$ space.
\begin{lemma}\label{lem:cutoff}\cite{GSS26}
Let $g$ be a closed positive current in a K\"ahler class on a normal projective variety $P$, smooth and
K\"ahler on a Zariski open set $P^{\circ}\subset P_{\reg}$. There exist $0\le\chi_j\le1$ in
$C_c^\infty(P^{\circ})$, eventually equal to one on every compact subset, such that
\[
\|1-\chi_j\|_{L^2(\mu_g)}+\|\nabla\chi_j\|_{L^2(\mu_g)}\longrightarrow0 .
\]
\end{lemma}

The following elementary lemma is also useful when we identify the metric completion of a given singular metric and the limit of its $\RCD$ approximation.
\begin{lemma}\label{lem:identify}
Suppose that $P^{\circ}$ in Lemma~\ref{lem:cutoff} is connected and embeds locally isometrically as a
full-measure open subset of a complete $\RCD(K,2n)$ space $(\cZ,d_{\cZ},\mu_{\cZ})$ of full support,
with $\mu_{\cZ}|_{P^{\circ}}=\mu_g$. Then $d_{\cZ}|_{P^{\circ}}=d_g$, the space $\cZ$ is the metric
completion of $(P^{\circ},d_g)$, and $\Capa_2(\cZ\setminus P^{\circ})=0$.
\end{lemma}

\begin{proof}
We first compare the two distances on $P^{\circ}$. Take $a,b\in P^{\circ}$ and let
$\gamma$ is a piecewise smooth curve in $P^{\circ}$ joining them. Subdividing the curve $\gamma$ into sufficiently small segments, then the local
isometry and additivity of length give
$L_{d_{\cZ}}(\gamma)=L_g(\gamma).$ $\cZ$ is a length space, so $d_{\cZ}(a,b)\le L_g(\gamma)$. Taking the infimum over such curves proves $d_{\cZ}(a,b)\le d_g(a,b)$.

Fix $a\in P^{\circ}$ and $A>0$, and set
$f(x)=\min\{A,d_g(a,x)\}$ on $P^{\circ}$. This function is locally Lipschitz,
with $|\nabla f|_g\le1$ almost everywhere. Let $\chi_j$ be the cut-offs of
Lemma~\ref{lem:cutoff}, and extend $f_j=\chi_j f$ by zero to $\cZ$.
Since $\chi_j$ has compact support in the open subset
$P^{\circ}$, the extended function $f_j$ is Lipschitz. Also, simple calculation gives
\begin{equation}\label{eqn:fj}
 \|f_j-f\|_{L^2(\mu_{\cZ})}
 \le A\|1-\chi_j\|_{L^2(\mu_g)}\longrightarrow0,
 \qquad
 |\nabla f_j|\le\chi_j+A|\nabla\chi_j|_g\quad\mu_{\cZ}\text{-a.e.}
\end{equation}
Here we have used  $P^\circ$ has full support
$\mu_{\cZ}(\cZ)=\mu_g(P^{\circ})$.
It follows from ~\eqref{eqn:fj} that 
$f\in W^{1,2}(\cZ)$ and $|\nabla f|\le1$ almost everywhere. Then
by the Sobolev-to-Lipschitz property of RCD spaces, $f$ has a
$1$-Lipschitz representative $\widetilde f$ on $\cZ$. Hence
\[
 \min\{A,d_g(a,b)\}=\widetilde f(b)-\widetilde f(a)
 \le d_{\cZ}(a,b).
\]
Letting $A\to\infty$ proves $d_g(a,b)\leq d_{\cZ}(a,b)$ so $d_{\cZ}|_{P^{\circ}}=d_g$ is proved.

By uniqueness of the metric completion, it remains to show that $P^{\circ}$ is dense in $\cZ$.
Full support means that every nonempty open ball in $\cZ$ has positive $\mu_{\cZ}$-measure.
Since $\mu_{\cZ}(\cZ\setminus P^{\circ})=0$, every such ball meets $P^{\circ}$. Thus $P^{\circ}$ is dense in $\cZ$.
Finally, $\Capa_2(\cZ\setminus P^{\circ})=0$ follows directly from Lemma~\ref{lem:cutoff}.
\end{proof}

\subsection{The Monge--Amp\`ere equation}
We recall the existence theorem for twisted K\"ahler-Einstein metrics on a log canonical pair, c.f. \eqref{eq:KE}. Pulled back to the log resolution of
\S\ref{ss:conv}, the equation reads
\begin{equation}\label{eqn:MA}
\langle(\varrho^*\theta+\ddc u)^n\rangle=e^{u}\prod_i|s_i|^{2a_i}_{h_i}\widetilde\Omega,
\end{equation}
where $\varrho^*\theta$ is semipositive and big and $a_i\ge-1$.

\begin{theorem}[Berman--Guenancia]\label{thm:BG}
There is a unique $\varphi\in\cE^1(X,\theta)$ solving $\MA_\theta(\varphi)=e^{\varphi}\Omega$. The
current $\omega=\theta+\ddc\varphi$ is smooth and K\"ahler on $\Xo$, where
$\Ric(\omega)=-\omega+\xi$.
\end{theorem}

The following lemma gives the potential estimate of $\varphi$ towards the non-klt locus \cite{DGG,So17}.

\begin{lemma}\label{lem:minusinfty}
Let $\varphi$ be a $\theta$-psh function on $X$ with $\int_{\Xo}e^{\varphi}\,\Omega<\infty$. Then
$\varphi\equiv-\infty$ on $\Sigma$. In particular, $\varphi(y)\to-\infty$ as $y\to\Sigma$.
\end{lemma}

\begin{proof}We argue by contradiction.
Suppose there is a point $x_0\in\Sigma$ with $\varphi(x_0)>-\infty$. Let $\rho$ be the dlt modification map in \eqref{eq:adapted}, and pick a divisor $E:=E_1$ with
$a_1=-1$ lying over $x_0$. Hence there is a point $y_0\in E$ with $\varrho(y_0)=x_0$. Let $P$ be a polydisc centered at
$y_0$ and $z_1,z_2,\cdots,z_n$ be the coordinate functions on $Y$. Further suppose the total boundary divisor is defined by $\{z_1\cdots z_k=0\}$ and $E$ is defined by $\{z_1=0\}$. Let  $\rho$ be a smooth
local potential function of $\theta$, then the function
$u=\varrho^*\varphi$ satisfies $u(y_0)=\varphi(x_0)$, and $u+\rho$ is psh on $P$.   Since $\varphi(x_0)>-\infty$, the restriction of $u+\rho$ to $E\cap P$ is psh and not identically $-\infty$, hence
$u(0,z')>-\infty$ for almost every $z'$. Then the density of $\varrho^*\Omega$ (or the RHS of \eqref{eqn:MA}) is at
least $c|z_1|^{-2}w(z')$ with $w>0$ near $y_0$. For a fixed $z'$ with $u(0,z')>-\infty$, the
sub-mean value inequality on circles and Jensen's inequality give
\begin{gather*}
\frac1{2\pi}\int_0^{2\pi}e^{(u+\rho)(re^{\sqrt{-1}t},z')}\,dt\ \ge\ e^{(u+\rho)(0,z')}\qquad(0<r<1),\\
\int_{|z_1|<1}e^{u+\rho}\,\frac{\sqrt{-1}\,dz_1\wedge d\bar z_1}{|z_1|^{2}}
\ \ge\ c\,e^{(u+\rho)(0,z')}\int_0^1\frac{dr}{r}=\infty .
\end{gather*}
This contradicts the finiteness of $\int e^{u}\varrho^*\Omega$. Thus
$\varphi(x_0)=-\infty$. Finnaly, the upper semicontinuity of $\varphi$ then gives $\varphi(y)\to-\infty$ as $y\to\Sigma$.
\end{proof}

\section{Monge--Amp\`ere approximation and the RCD bound}\label{sec:approx}

\subsection{The compact klt case}
In this subsection, we extend the compact RCD theorem of Guo-Song-Sturm
\cite[Theorem 1.1] {GSS26} for twisted K\"ahler-Einstein metics to pairs (twisted by current induced by boundary divisor). The idea is to regularize the boundary as in \cite[proof of Proposition 2.3]{FGSW26a}
before applying that theorem.

\begin{lemma}\label{lem:cptklt}
Let $(Z,\Delta_Z)$ be a projective klt pair, and let $\alpha$ be a smooth
K\"ahler form. Suppose $\omega_Z=\alpha+\ddc v$ is a K\"ahler current with bounded potential, smooth on
$Z^{\circ}=Z_{\reg}\setminus\Supp\Delta_Z$, and satisfying
$\Ric(\omega_Z)=-\omega_Z+\tau+[\Delta_Z]$ for a smooth semipositive form $\tau$. Then the metric
completion of $(Z^\circ,\omega_Z)$ is a compact noncollapsed $\RCD(-1,2n)$ space and is homeomorphic to $Z$.
\end{lemma}

\begin{proof}
Write $\Delta_Z=\sum_ib_iZ_i$. Take Cartier multiples $(s_i)=m_iZ_i$ and metrics $h_i$ with curvature
$\Theta_i$. For $a_i=b_i/m_i$, a smooth function $F$ and an adapted volume measure $\Omega_Z$ for
$Z$, the equation is
\[
\omega_Z^n=e^{v}\sigma,\qquad
\sigma=e^{F}\prod_i|s_i|_{h_i}^{-2a_i}\,\Omega_Z.
\]
The density $d\sigma/d\Omega_Z$ lies in
$L^p(\Omega_Z)$ for some $p>1$. 

Let $\omega_\delta=\alpha+\ddc v_\delta$ solve the regularized equation
\[
\omega_\delta^n=e^{v_\delta}\sigma_\delta,\quad
\sigma_\delta=e^{F}\prod_i\bigl(|s_i|_{h_i}^2+\delta\bigr)^{-a_i}\,\Omega_Z.
\]
As in \cite[ Proposition 3.1]{CCHSTT25}, the potentials $v_\delta$
are uniformly bounded and $\omega_\delta\to\omega_Z$ in
$C^\infty_{\mathrm{loc}}(Z^{\circ})$ as $\delta\downarrow0$.
Moreover,
\[
\begin{aligned}
\Ric(\omega_\delta)
&=-\omega_\delta+\tau+\sum_ia_i\Bigl(\Theta_i+\ddc\log\bigl(|s_i|^2_{h_i}+\delta\bigr)\Bigr)\\
&\ \ge\ -\omega_\delta-C\alpha .
\end{aligned}
\]
In addition, \cite[Theorem 1.2]{CCHSTT25} gives the strict positivity $\omega_\delta\ge c\alpha$. The
regularized metric is smooth on $Z_{\reg}$, has the adapted $L^p$ bound, and satisfies
$\Ric(\omega_\delta)\ge-A\omega_\delta$ with $A$ independent of $\delta$, hence \cite[Theorem 1.1]{GSS26} gives a noncollapsed
$\RCD(-A,2n)$ completion of $(Z^\circ,\omega_\delta)$. 

The diameter estimate of Guo--Phong--Song--Sturm
\cite[Theorem~3.1]{GPSS23} gives a uniform diameter bound, independent of $\delta$, for these $\RCD$ spaces.
Fix $p\in Z^{\circ}$. Local smooth convergence near $p$ gives a uniform positive lower bound
for the volume of a fixed small ball. By stability of noncollapsed $\RCD$ spaces, there is
a pointed measured subsequential limit $(Z_\infty,d_\infty,\mu_\infty)$ of
$(Z^\circ,d_{\omega_\delta},\omega_\delta^n/n!)$. Local smooth convergence of $\omega_\delta$ also identifies
\(Z^\circ\) with an open, locally isometric subset of $Z_\infty$. The total volume of the limit is at most
$\int_Z\alpha^n/n!=\int_{Z^{\circ}}\omega_Z^n/n!$ by pointed volume
convergence \cite{DPG18}. The identified copy of $Z^{\circ}$ therefore
has full measure. Lemma~\ref{lem:identify} then identifies the limit $\RCD$ space $Z_\infty$ with
the intrinsic completion of $Z^\circ$.

By Honda's criteria for almost smooth space \cite[Theorem 1.1]{HS25}, $(Z_\infty,d_\infty,\mu_\infty)$ is indeed
$\RCD(-1,2n)$. The metric completion is homeomorphic
to the underlying complex analytic variety $Z$ by \cite[Theorem 3]{Sz25}.
\end{proof}

\subsection{Approximation of the log canonical pair}\label{ss:dlt} In this subsection, we approximate the twisted K\"ahler-Einstein metric on the log canonical pair $(X,\Delta)$ by compact klt $\RCD$ spaces Guo-Song-Sturm \cite{GSS26}. For this, we first choose a projective $\bQ$-factorial dlt modification
\[
\pi\colon(X',\Delta')\longrightarrow(X,\Delta),\qquad K_{X'}+\Delta'=\pi^*(K_X+\Delta).
\]
$\pi$ can be taken to be an isomorphism over $\Xo$ \cite[Theorem 2.10]{FH21}, see also \cite{KK}. Put
$D'=\lfloor\Delta'\rfloor$. For $0<t<1$, the pair $(X',\Delta'_t)$ with $\Delta'_t=\Delta'-tD'$ is klt.
Suppose $mD'$ is Cartier, and fix a smooth metric $h_{D'}$ on the line bundle associated with $mD'$.
Let $s_{mD'}$ be the canonical section of $mD'$ and set
\[
q_{D'}=\log\|s_{mD'}\|_{h_{D'}}^{\frac{2}{m}}\leq 0,
\]
so that $\ddc q_{D'}=[D']-\Theta_{D'}$. Fix an ample form $\eta$ such that $\eta+\Theta_{D'}\ge0$, and set
\begin{equation}\label{eq:thetat}
\theta_t=\pi^*\theta+t\eta,\qquad \xi_t=\pi^*\xi+t(\eta+\Theta_{D'}),\qquad
\Omega_t=e^{tq_{D'}}\pi^*\Omega .
\end{equation}
Then $\Omega_t$ is adapted to $(X',\Delta'_t)$.

\begin{lemma}\label{lem:approx}
Let $\omega_t=\theta_t+\ddc\varphi_t$ be the bounded solution of $\omega_t^n=e^{\varphi_t}\Omega_t$, then as $t\downarrow0$,
\begin{equation}\label{eq:decr}
\varphi_t\downarrow\pi^*\varphi\ \text{ on }X',\qquad \omega_t\to\omega\ \text{ in }C^\infty_{\mathrm{loc}}(\Xo).
\end{equation}
\end{lemma}

\begin{proof}Fix a fixed $t$, the equation $\omega_t^n=e^{\varphi_t}\Omega_t$ admits a bounded solution \cite{EGZ09,BG14}, and it gives that
$\Ric(\omega_t)=-\omega_t+\xi_t+[\Delta'_t]$.  Since $\theta_s\le\theta_t$ and
$\Omega_s\ge\Omega_t$ for $0<s<t$, comparison principle
\cite[Corollary 2.3]{BEGZ10} gives
\[
 \pi^*\varphi\le\varphi_s\le\varphi_t\qquad(0<s<t).
\]
Hence the decreasing limit $v$ is $\pi^*\theta$-psh and has full mass because
$v\ge\pi^*\varphi$ \cite[Proposition 2.14]{BEGZ10}.
Monotone continuity on $\Xo$ gives
$\MA_{\pi^*\theta}(v)=e^v\pi^*\Omega$. Uniqueness among full-mass solutions \cite[\S3.2]{BG14}
therefore gives $v=\pi^*\varphi$.
The local convergence is smooth by the regularity argument in
\cite[Proposition 3.1]{CCHSTT25}.
\end{proof}

\begin{lemma}\label{lem:rcdlimit}
For $p\in\Xo$, the completions of $(X',\omega_t,p)$ converge in the pointed measured
Gromov--Hausdorff topology to $(\Xh,d,\mu,p)$, which is a noncollapsed $\RCD(-1,2n)$ space.
\end{lemma}

\begin{proof}
By Lemma ~\ref{lem:cptklt} and Lemma~\ref{lem:approx}, the completion of $(X',\omega_t,p)$ is a noncollapsed $\RCD(-1,2n)$ space.
Smooth convergence of $\omega_t$ on $X^\circ$ shows that every subsequential pointed limit
$(\cZ_\infty,d_\infty,\mu_\infty)$ of $(X',\omega_t,p)$ contains $\Xo$ locally isometrically.
Stability of noncollapsed RCD spaces implies that  $(\cZ_\infty,d_\infty,\mu_\infty)$ is indeed $\RCD(-1,2n)$.
Moreover, pointed volume convergence \cite{DPG18} and the full mass of $\mu$ give
\[
\begin{aligned}
\mu_\infty(\cZ_\infty)
&\le\lim_{t\downarrow0}\frac1{n!}\int_{X'}\theta_t^n\\
&=\frac1{n!}\int_X\theta^n
=\mu(\Xo).
\end{aligned}
\]
Conversely, smooth convergence of $\omega_t$ on $X^\circ$ gives $\mu_\infty(\cZ_\infty)\geq\mu(X^\circ)$. Once we have the measure equality $\mu_\infty(\cZ_\infty)=\mu(X^\circ)$, applying Lemma~\ref{lem:identify} to the $\RCD$ space $(\cZ_\infty,d_\infty,\mu_\infty)$ and
$(X^\circ,d_{\omega},\omega^n/n!)$ therefore identifies  $\cZ_\infty$
with $\Xh$, the completion of $(X^\circ,\omega)$. 

\end{proof}

\subsection{A Schwarz estimate on the klt locus} In this subsection, we give a partial Schwarz lemma of the constructed twisted K\"ahler-Einstein current on the log canonical space. Such an estimate is obtained in
the klt setting, c.f. \cite{CCHSTT25}. The trick is to use a log barrier function centered at the non-klt locus in Yau's standard $C^2$ estimate.

Fix an ample line bundle $A$ on $X$ with a Hermitian metric $h_A$ whose curvature form $\theta_A$
satisfies $\theta_A\le C_A\theta$. Choose sections $s_i$ generating $\mathcal I_\Sigma\otimes A^m$ for
$m\gg1$ and put
\begin{equation}\label{eq:psiS}
\psiS=b\log\sum_i|s_i|^2_{h_A^m}\le0,\qquad 0<b\le(2mC_A)^{-1},
\end{equation}
after scaling the sections. Then $\ddc\psiS\ge-\theta/2$. 

\begin{proposition}\label{prop:schwarz}
There is $C>0$ such that
\begin{equation}\label{eq:lowerbarrier}
\varphi\ge\psiS-C\quad\text{on }X .
\end{equation}
For each $W\Subset\Xk$ there is $c_W>0$ such that $\omega\ge c_W\theta$ as currents on $W$. In
particular, $\omega$ is a K\"ahler current on the klt locus.
\end{proposition}

\begin{proof}
The logarithmic lower of potential $\varphi$ \eqref{eq:lowerbarrier}  is proved in \cite[Proposition 5.9]{DGG}, or one may also adapt the proof of \cite[Lemma 3.6]{So17}.   

We now return to the partial Schawz estimate on the klt locus. Let $\theta_{\FS}=\ell^{-1}\omega_{\FS}|_X$ for a projective
embedding of $X$. Then, for some $a\ge1$,
\[
a^{-1}\theta\le\theta_{\FS}\le a\theta.
\]
Write $\mathcal T_t=\tr_{\omega_t}\pi^*\theta_{\FS}$, then the Chern--Lu inequality for the map to projective space gives
\[
\Delta_t\log\mathcal T_t\ge-1-\Lambda\mathcal T_t,\qquad \textnormal{on}\qquad \Xo,
\]
where $\Lambda$ is an upper bound for the bisectional curvature of the target. At fixed $t$, one has $\omega_t\ge c_t\theta_t$  by \cite[Theorem 1.2]{CCHSTT25}. In particular,
$\mathcal T_t$ is bounded above for fixed $t$.

Take $q\le0$, smooth on $\Xo$ with logarithmic poles on $X\setminus\Xo$ and
$\ddc q\ge-C_q\theta$, using generators of its ideal as in \eqref{eq:psiS}. For
$A>2a\Lambda+2$, choose $\delta>0$ with $A/2-\delta C_q\ge a\Lambda+1$. The function
\[
H=\log\mathcal T_t-A\varphi_t+A\pi^*\psiS+\delta\pi^*q
\]
attains its maximum in $\pi^{-1}\Xo$ and satisfies
\[
\begin{aligned}
\Delta_tH
&\ \ge\ -(1+An)-\Lambda\mathcal T_t+(A/2-\delta C_q)\tr_{\omega_t}\pi^*\theta\\
&\ \ge\ -(1+An)+\tr_{\omega_t}\pi^*\theta .
\end{aligned}
\]
At its maximum, $\mathcal T_t\le a(1+An)$ and $\varphi_t\ge\pi^*\varphi\ge\pi^*\psiS-C$. This bounds
$\sup H$ independently of $t,\delta$. Letting $\delta\to0$ at fixed $t$ and using
$\varphi_t\le\sup\varphi_{1/2}$ for $t\le\frac12$ gives, uniformly,
\begin{equation}\label{eq:schwarzt}
\begin{aligned}
\tr_{\omega_t}\pi^*\theta_{\FS}
&\le C\,e^{A(\varphi_t-\pi^*\psiS)}\\
&\le C'e^{-A\pi^*\psiS}
\quad\text{on }\Xo,\qquad0<t\le\tfrac12 .
\end{aligned}
\end{equation}
Letting $t\rightarrow 0$ and applying Lemma~\ref{lem:approx}, we obtain
\begin{equation}\label{eq:schwarz}
\tr_\omega\theta_{\FS}\le C\,e^{A(\varphi-\psiS)}\quad\text{on }\Xo .
\end{equation}
On $W\Subset\Xk$, the right-hand side is bounded. Thus $\omega\ge c_W\theta$ on $W\cap\Xo$,
and this inequality extends as a current inequality to the normal space $X$.
\end{proof}
\section{Metric completion and identification with the klt locus}\label{sec:distance}
In this section, we relate the metric completion to the algebraic decomposition
$X=\Xk\sqcup\Sigma$.  The goal is to give a proper and surjective 
completion map $\Phi\colon\Xh\to\Xk$, which extends the identity map on $X^\circ$,  by obtaining distance estimates towards $\Sigma$ and away from $\Sigma$ separately. Then
local holomorphic sections argument will separate distinct points in a fiber of $\Phi$, proving that $\Phi$
is injective and hence a homeomorphism.

\subsection{The non-klt locus is at infinite distance} In this subsection, we first use finite energy of potential to bound the potential from below on every bounded
metric ball, which , combined with the $-\infty$ estimate of the potential Lemma ~\ref{lem:minusinfty}, show that $\Sigma$ is at infinite distance.

If $X$ is the central fiber of a stable degeneration, an analogous theorem is proved in \cite{So17}. There, the partial $C^0$ estimate of
\cite[Corollary 5.1]{So17} gives a pluricanonical section which is nonzero at a 
finite-distance limit. Comparison with the canonical volume form then bounds the potential from
below there. Now we use mean value inequality  to  bound the potential from below  on finite-distance metric balls directly. Compare with \cite[Corollary 6.2, (6.28)]{So17}.

\begin{proposition}\label{prop:distance}
For $p\in\Xo$ and $R<\infty$ there is $C(p,R)$ such that $\varphi\ge-C(p,R)$ on $B_d(p,R)\cap\Xo$.
Consequently, the
inclusion of $\Xo$ extends to a Lipschitz map $\Phi\colon\Xh\to\Xk$, on bounded balls for the ambient
Fubini--Study distance, with $\Phi^{-1}(\Xo)=\Xo$.
\end{proposition}

\begin{proof}
Set $u=\sup_X\varphi-\varphi\ge0$. We first prove that $\|\nabla u\|_{L^2(\mu)}$ is  following \cite{BG14}. Let
$v=-u\le0$ and define its truncation
\[
v_j=\max\{v,-j\},\qquad \omega_{[j]}=\theta+\ddc v_j.
\]
The potentials $v_j$ are bounded and $\theta$-psh, so $\omega_{[j]}$ is a closed positive current.
 Integration by parts 
\cite[Theorem 1.14]{BEGZ10} gives
\[
\begin{aligned}
\int dv_j\wedge d^c v_j\wedge\omega_{[j]}^{n-1}
&=\int(-v_j)\bigl(\omega_{[j]}-\theta\bigr)\wedge\omega_{[j]}^{n-1}\\
&\le\int(-v_j)\,\omega_{[j]}^{n}.
\end{aligned}
\]
Let $E_j=\{v>-j\}$, then the measures $\omega_{[j]}^n$ and $\langle\omega^n\rangle$
agree on $E_j$ by locality of M\"onge-Amp\`ere measure.  They also have the same total mass because $\varphi$ has full mass
\cite[\S2]{BEGZ10}. Since $-v_j=j\le u$ on $E_j^c$, it follows that
\[
\begin{aligned}
\int(-v_j)\,\omega_{[j]}^n
&=\int_{E_j}u\,\langle\omega^n\rangle
  +j\int_{E_j^c}\langle\omega^n\rangle\\
&\le\int u\,\langle\omega^n\rangle<\infty,
\end{aligned}
\]
where the last integral is finite because $\varphi\in\cE^1(X,\theta)$.
On every compact subset of $\Xo$, we have $v_j=v$ and $\omega_{[j]}=\omega$ for all
sufficiently large $j$. The preceding uniform energy bound
and  exhaustion of $\Xo$ yield
\begin{equation}\label{eq:energy}
u\in L^1(\mu),\qquad|\nabla u|\in L^2(\Xo,\mu).
\end{equation}
Then standard truncation argument shows that $u\in W^{1,2}_{\mathrm{loc}}(\Xh)$, and on $\Xo$, one has
\[
\Delta_\omega u=2\tr_\omega\theta-2n\ge-2n.
\]
Testing with $\chi_j\zeta$ shows that this inequality holds weakly on $\Xh$, since the cut-off error is at most $\|\zeta\|_\infty\|\nabla u\|_2\|\nabla\chi_j\|_2$. The mean-value inequality \cite{AGS15,St95}, together with volume doubling, gives
\[
\sup_{B_d(p,R)\cap\Xo}u\ \le\ C(n,R)\Bigl(\frac1{\mu(B_d(p,R))}\int_{B_d(p,2R)}u\,d\mu+nR^2\Bigr).
\]
 Since $u\to +\infty$ along the non-klt locus $\Sigma$ by Lemma~\ref{lem:minusinfty}, compactness of $X$ implies that the closure $K_R$ of $B_d(p,R)\cap\Xo$
in $X$ satisfies $K_R\Subset\Xk$. In particular, $d(p,q_j)\to\infty$ whenever $q_j\in\Xo$ tends in $X$ to a point of $\Sigma$.

The strict positivity $\omega\ge c_R\theta_{\FS}$ in Proposition~\ref{prop:schwarz} then gives the extension of the indentity map on $X^\circ$
\begin{equation}\label{eq:PhiLip}
\begin{gathered}
\Phi\colon\Xh\longrightarrow\Xk,\qquad\\
d_{\FS}(\Phi (y),\Phi (z))\le C_R\,d(y,z)\quad(y,z\in B_d(p,R)).
\end{gathered}
\end{equation}
Finally, we show that $\Phi^{-1}(X^\circ)=X^\circ$. Suppose
 $\Phi(y)\in\Xo$. A sequence in $\Xo$ converging metrically to
$y$ converges analytically to $\Phi(y)$ by \eqref{eq:PhiLip}. By the smoothness of  metric $\omega$ near $\Phi(y)$, this sequence also convergence to $\Phi(y)$ in metric topology. Hence $y\in X^\circ$.
\end{proof}
\begin{remark}\label{rem:add}  Proposition \ref{prop:distance} may also be proved by adapting the method of Song \cite[Section 6]{So17}. The idea is to compare the sub-log estimate of potential \cite{DGG,So17} near $\Sigma$ with the norms of a fixed generating system of local holomorphic sections, while the approximation there should be replaced by the compact klt approximation in this paper.
\end{remark}
\subsection{Volume bounds and compactness over the klt locus}\label{sec:compact}
In
Proposition~\ref{prop:distance}, we prove that the metric completion $\hat X$ has infinite distance towards the non-klt locus $\Sigma$. Next we show that every point in $\Xk$ occurs at finite distance and that the completion
map $\Phi$ is proper from $\hat X$ to $\Xk$. The key input, following the idea of Fu-Guo-Song \cite{FGS20}, is a lower bound for the volume of small metric balls,
obtained from an auxiliary Monge--Amp\`ere equation. 

Let $\varrho\colon\widetilde X\to X$ be a log resolution
isomorphic over $\Xo$, let $\vartheta=\varrho^*\theta$ and set $\widetilde\varphi=\varrho^*\varphi$.
With the notation of \eqref{eq:adapted}, we have the pull-back equation
\begin{equation}\label{eq:resMA}
\MA_\vartheta(\widetilde\varphi)=f\,\widetilde\Omega,\qquad
f=e^{\widetilde\varphi}\prod_i|s_i|_{h_i}^{2a_i},\qquad V=\int_{\widetilde X}\vartheta^n .
\end{equation}
For $W\Subset\Xk$, we have the potential estimate and volume density estimate
\begin{equation}\label{eq:LP}\widetilde\varphi\leq C_W\quad\textnormal{on}\quad\varrho^{-1}W, \quad\textnormal{and}\quad
f\in L^{p^*}(\varrho^{-1}W,\widetilde\Omega) \quad \textnormal{for some} \quad p^*>1.\end{equation}

\begin{lemma}\label{lem:volume}
For each compact $K\subset\Xk$ there exist $c_K>0$, $\sigma\in(0,1)$ and $r_K\in(0,1]$ such that
\begin{equation}\label{eq:volume}
\mu\bigl(B_d(q,r)\bigr)\ge c_K\,r^{2n/\sigma},\qquad q\in K\cap\Xo,\quad 0<r\le r_K .
\end{equation}
\end{lemma}
\begin{proof}
Choose a compact set  $W\Subset\Xk$ containing $K$. On $W\cap\Xo$, Proposition~\ref{prop:schwarz}
bounds $\omega$ from below by a positive multiple of the Fubini--Study metric. We may therefore choose $r_K\in(0,1]$ so that, for
$q\in K\cap\Xo$ and $0<r\le r_K$,
$B=B_d(q,r)$ satisfies $E=B\cap\Xo\subset W$. We identify $E$ with its lift to the resolution
and write $\chi_E$ for its indicator function.

Following Fu-Guo-Song \cite{FGS20}, we construct an auxiliary potential by increasing
the Monge--Amp\`ere density on $E$. Choose $1<p<p^*$, where $p^*$ is given by \eqref{eq:LP}, and set
\[
\frac1p=\sigma+\frac{1-\sigma}{p^*},\qquad
m=\frac1V\int_E f\,\widetilde\Omega=\frac{n!\,\mu(B)}V,\qquad
A=\tfrac12m^{-\sigma}.
\]
Then $0<m\le1$ and $Am=\tfrac12m^{1-\sigma}\le\tfrac12$. Interpolation gives
\[
A\|\chi_Ef\|_{L^p}
\le A(Vm)^\sigma\|f\|_{L^P(\varrho^{-1}W)}^{1-\sigma}\le C_W.
\]
Then consider the auxiliary equation
\begin{equation}\label{eq:auxMA}
(\vartheta+\ddc\psi)^n=
\left(A\chi_Ef+\frac{V(1-Am)}{\int_{\widetilde X}\widetilde\Omega}\right)\widetilde\Omega,
\qquad\sup_{\widetilde X}\psi=0.
\end{equation}
By the choice of $A$ and $m$, the total mass of RHS of \eqref{eq:auxMA} is $V$, and has uniformly bounded $L^p$ norm.
By \cite[Theorems 3.1 and 4.1]{BEGZ10}, which extend Ko\l odziej's  estimate
\cite{Kol98}, it admits a solution with $\|\psi\|_\infty\le C_W$.
Put
\[
\omega_\psi=\vartheta+\ddc\psi\qquad\textnormal{and}\qquad u=\psi-\widetilde\varphi.
\]
On $E$, the mixed Monge--Amp\`ere inequality \cite[Theorem 1.3]{Di09} gives
\[
\omega_\psi\wedge\omega^{n-1}\ge A^{1/n}\omega^n.
\]
This implies, in the distributional sense,
\begin{equation}\label{eq:Fineq}
|u|\le C_W,\qquad\Delta_\omega u\ge2n(A^{1/n}-1)\quad\text{on }E,
\end{equation}

To extend this inequality to $B$, we first verify that $u$ has finite energy on $E$.
On a coordinate chart of the resolution, let $v\ge0$ be a bounded psh potential of either
$\omega_\psi$ or $\varrho^*\omega$, and put $T=(\varrho^*\omega)^{n-1}$.
For a nonnegative smooth cutoff $\eta$, integration by parts with bounded potentials
\cite[\S1.5]{BEGZ10} gives
\[
\begin{aligned}
2\int\eta\,dv\wedge d^cv\wedge T
&=\int v^2\ddc\eta\wedge T-2\int\eta v\,\ddc v\wedge T\\
&\le C_\eta\|v\|_\infty^2\int_{\Supp\eta}\beta\wedge T<\infty,
\end{aligned}
\]
where $\beta$ is a smooth K\"ahler form on the chart. By the compactness of
$\varrho^{-1}(\overline W)$, we obtain $\int_E|\nabla u|^2\,d\mu<\infty$.
Since $u$ is also bounded, clearly $u\in W^{1,2}_{\mathrm{loc}}(B)$. A standard truncation argument, using the cut-off functions $\chi_j$, yields that
\eqref{eq:Fineq} holds weakly on $B$.

Choose a  cut-off function $0\le\zeta\le1$ compactly supported in $B$, equal to one on $B_d(q,r/2)$, with
$|\Delta\zeta|\le C_n r^{-2}$ \cite[Lemma 3.1]{MN19}. Testing the weak inequality \eqref{eq:Fineq} against $\zeta$ gives
\[
2n(A^{1/n}-1)\int_B\zeta\,d\mu
\le\int_B u\Delta\zeta\,d\mu
\le C_Wr^{-2}\mu(B).
\]
Since $\int_B\zeta\,d\mu\ge\mu(B_d(q,r/2))$, Bishop--Gromov comparison and $r\le1$
yield $A^{1/n}\le1+C_Wr^{-2}\le C'_Wr^{-2}$. Hence, we obtain the volume lower bound
\[
\mu(B)=\frac{V}{n!}(2A)^{-1/\sigma}\ge c_Kr^{2n/\sigma}.
\]
\end{proof}

We can now turn the volume estimate into the required compactness statement.

\begin{proposition}\label{prop:proper}
The map $\Phi\colon\Xh\to\Xk$ is proper and surjective. 
\end{proposition}

\begin{proof}
Fix a maximal $r$-separated set $\{q_i\}\subset K\cap\Xo$, then the
$r/2$-balls are disjoint. By Lemma~\ref{lem:volume},
\[
\#\{q_i\}\,c_K(r/2)^{2n/\sigma}\le\mu(\Xh)<\infty .
\]
Thus the closure of $(K\cap\Xo)$ in $\widehat X$ is compact. For an open $W$ with $K\subset W\Subset\Xk$,
$\Phi^{-1}(K)$ is closed in the compact set $\overline{\Xo\cap W}$. This proves that $\Phi$ is proper. The
image of $\Phi$ is closed in $\Xk$ and contains the dense set $\Xo$, so $\Phi$ is also surjective.

\end{proof}

\subsection{Injectivity}\label{sec:sections}

Having proved that $\Phi$ is proper and surjective, we complete the identification by
the local point-separation argument of Sz\'ekelyhidi \cite{Sz25}, see also \cite{FGSW26a}.

\begin{proposition}\label{prop:injective}
The map $\Phi\colon\Xh\to\Xk$ is injective.
\end{proposition}

\begin{proof}
The argument is a local version of the partial $C^0$ estimate of Tian \cite{Tia} and Donaldson--Sun \cite{DS}. We give a sketch, since the argument is standard.
Fix $x\in\Xk$ and Stein neighborhoods $x\in U'\Subset U\Subset\Xk$.
Their inverse images under $\Phi$ are relatively compact by
Proposition~\ref{prop:proper}. Equation \eqref{eq:LP} gives bounded local potentials and
local $L^p$ density bounds for some $p>1$, while Proposition~\ref{prop:schwarz} shows
$\omega\ge c_U\theta$ on $U$. Moreover,
$\Ric(\omega)=-\omega+\xi+[\Delta]\ge-\omega$ holds smoothly  on $U\cap X_{\reg}$,
and $\Xh$ is $\RCD(-1,2n)$ by Lemma~\ref{lem:rcdlimit}.

For a noncollapsed $2n$-dimensional RCD space $\widehat Z$, we define the $\varepsilon$ regular set introduced in Liu-Sz\'ekelyhidi \cite{LS22}
\[
\Theta_{Z}(z)=\lim_{r\downarrow0}
\frac{\mathcal H^{2n}(B_{Z}(z,r))}{\omega_{2n}r^{2n}},
\qquad
\cR_\varepsilon(Z)=\{z:\Theta_{Z}(z)>1-\varepsilon\},
\]
where $\omega_{2n}$ is the volume of the Euclidean unit ball. \cite[Proposition 8]{Sz25} proves that, for some $\varepsilon_0>0$ depending on $(\widehat X,\omega)$,
$\Phi$ embeds 
$\cR_{\varepsilon_0}(\Xh)\cap\Phi^{-1}(U')$ as an open subset into $X_{\reg}$.
Then by \cite[Proposition 11]{Sz25}, it holds that the
singular set $V\setminus \mathcal R_\varepsilon(V)$
has capacity zero in any iterated tangent cone of $\widehat X$. By the zero capacity of singular sets of tangent cones of $\widehat X$, one can apply the construction of the peak section to separate points in $\Phi^{-1}(U')$,  
\cite[Theorem 5]{Sz25}. More precisely, if distinct $p,q\in\Phi^{-1}(x)$ existed, that argument would produce a bounded
holomorphic function near $x$ on $\Xo$ whose continuous metric extension separates
$p$ and $q$. 
\end{proof}

\begin{proof}[Proof of Theorem~\ref{thm:A}]
Lemma~\ref{lem:rcdlimit} gives the RCD structure and Proposition~\ref{prop:distance} shows that the strict log canonical locus is at infinite
distance. By Propositions~\ref{prop:proper} and~\ref{prop:injective}, $\Phi$ is a proper
continuous bijection onto the Hausdorff space $\Xk$, hence a homeomorphism extending the identity map on $\Xo$.
\end{proof}

For later use, we collect  the proved results of Part~\ref{part:one} which will be used  in Part~\ref{part:two}.

\begin{corollary}\label{cor:input}
Identify $\Xh$ with $\Xk$ through $\Phi$. Then $(\Xk,d,\mu)$ is a complete, hence proper,
$\RCD(-1,2n)$ space whose metric topology is the analytic topology, and
\begin{equation}\label{eq:input}
\varphi\in L^\infty_{\mathrm{loc}}(\Xk),\qquad\omega\ge c_W\theta\ \ (W\Subset\Xk),\qquad
\varphi\ge\psiS-C\ \text{ on }X .
\end{equation}
The set $\Xk\setminus\Xo$ has zero $2$-capacity, and the capacity cut-offs of Lemma~\ref{lem:cutoff}
may be used on $\Xk$.
\end{corollary}

\part{The orbifold cover and its metric completion}\label{part:two}

Throughout Part~\ref{part:two}, $\omega$ is the twisted K\"ahler--Einstein current of \eqref{eq:KE}, and we
identify $\Xh$ with $\Xk$ as in Corollary~\ref{cor:input}. We write $B(x,r)$ for metric balls in
$(\Xk,d)$ and $B_Y(y,r)$ for metric balls in the completed cover.

\section{The completed cover}\label{sec:cover}

Recall that the log canonical pair $(X,\Delta)$ define the orbifold fundamental group $\Gamma:=\Gamma(X,\Delta)$. The main purpose of Part \ref{part:two} is to study the covering space $p^{\circ}\colon\XG\to\Xo$ of \eqref{eq:Gamma} induced by $\Gamma$ and the metric completion space $Y$ of $(X^\circ_\Gamma, (p^{\circ})^*\omega$. In particular, we will show that $Y$ is a complete space $\RCD$, and this implies that $\Gamma$ is virtually nilpotent in Part \ref{part:three}.

In this section, we identify the metric completion $Y$ of $(X^\circ_\Gamma, p^{\circ*}\omega)$ with a natural complex analytic extension of $X^\circ_\Gamma$, and the $\RCD$ assertion of $Y$ will be proved later in Section \ref{sec:global}.

Let
$e_i=\ord_\Gamma(\gamma_i)$, so that $e_i\mid m_i$. At a generic point of $B_i$ the cover is
$z=w^{e_i}$, so the pulled-back adapted density has exponent $e_i(1-b_i)-1$, that is, on the covering space $X^\circ_\Gamma$, the naturally induced boundary
coefficient is
\begin{equation}\label{eq:liftcoef}
b_i'=1-e_i(1-b_i)\in[0,1).
\end{equation}
In particular, the cone angle of the lifted metric is $2\pi e_i(1-b_i)\le2\pi$.

\begin{lemma}\label{lem:charts2}
Every point of $\Xk$ has a neighborhood $W$ on which each connected component of the restricted
cover $p^\circ$ has a finite normal analytic completion $q\colon V\to W$. These completions glue to a normal
analytic space $Y^{\mathrm{an}}\to\Xk$, to which the action of $\Gamma$ extends.
\end{lemma}

\begin{proof}
The proof in \cite{FGSW26b} applies verbatim, so we only sketch the proof.
Let $B^{\mathrm{orb}}=\sum_i(1-1/m_i)B_i\le B$. On $\Xk$ the pair $(X,B)$ is klt, and Braun's theorem
\cite[Theorem 1 and Corollary 3]{Br21} shows that the regional orbifold group of
$(X,B^{\mathrm{orb}})$ at every point of $\Xk$ is finite.  Hence the image in $\Gamma$ of
$\pi_1(W\cap\Xo)$ under the inclusion-induced map is finite for small open neighbourhood $W$. The Grauert--Remmert theorem \cite[Expos\'e XII, Theorem 5.4]{SGA} extends each component of the
cover over $W\cap\Xo$ to a finite normal map, and uniqueness allows these extensions to be glued and the deck transformations to be extended.
\end{proof}

Write $d_Y$ for the completed distance and
$p^{\mathrm{an}}\colon Y^{\mathrm{an}}\to\Xk$ for the analytic extension
constructed in Lemma~\ref{lem:charts2}.

\begin{lemma}\label{lem:metrican}
The identity on $\XG$ extends uniquely to a $\Gamma$-equivariant
homeomorphism
\[
 \iota\colon Y^{\mathrm{an}}\longrightarrow Y.
\]
The covering map extends uniquely to a $1$-Lipschitz map
$\varpi\colon Y\to\Xk$, with $\varpi\circ\iota=p^{\mathrm{an}}$.
\end{lemma}

\begin{proof}
Write $M=\XG$. Since $p^\circ$ preserves curve lengths,
\[
 d\bigl(p^\circ(a),p^\circ(b)\bigr)\le d_Y(a,b),\qquad a,b\in M.
\]
Completeness of $(\Xk,d)$ therefore gives the unique $1$-Lipschitz
extension $\varpi$. Moreover, if $p^\circ(a_j)\to x_\infty\in\Sigma$ in $X$, then,
for fixed $a_0\in M$, Proposition~\ref{prop:distance} gives
\[
 d_Y(a_0,a_j)\ge d\bigl(p^\circ(a_0),p^\circ(a_j)\bigr)
 \longrightarrow\infty.
\]
Thus no point over $\Sigma$ is added at finite distance.

The finite-chart construction and separation argument of
\cite[Proposition 4.1, Steps 1--3]{FGSW26b} apply verbatim and give
a topological embedding $\iota\colon Y^{\mathrm{an}}\to Y$ with
$\varpi\circ\iota=p^{\mathrm{an}}$. 

To prove surjectivity, let $(a_j)\subset M$ be Cauchy. Its projections
converge to some $x\in\Xk$ by the completeness in Corollary~\ref{cor:input}. Choose a chart neighborhood $W$ with
$B(x,4r)\Subset W$. A sufficiently late tail of the sequence $a_j$ projects into $B(x,r)$,
and any two of its points can be joined in $M$ by a curve of length
less than $r$. These curves project into $B(x,2r)$, so the tail lies
in one component over $W\cap\Xo$. Its finite extension $q\colon V\to W$
is proper, hence a subsequence converges analytically in the compact
set $q^{-1}(\overline{B(x,r)})$ to $a_\infty$. The image of $a_\infty\in Y^{\rm{an}}$ under $\iota$ is the metric limit of $(a_j)$. Thus $\iota$ is onto, and hence a homeomorphism.
The uniqueness of the extension $\varpi\colon Y\to\Xk$ and $\Gamma$-equivariance follow from the density of $M$, since deck
transformations preserve the metric on $M$.
\end{proof}

Having identified the two completions, we can work in finite analytic
charts while measuring all distances with $d_Y$.

\begin{lemma}\label{lem:covergeometry}
Let $q\colon V\to W$ be a finite chart.
If $B(z,4r)\Subset W$, every connected component $A$ of
$q^{-1}(B(z,r))$ satisfies
\begin{equation}\label{eq:diam}
 \diam_{d_Y}A\le6r\,\deg q.
\end{equation}
The space $Y$ is a proper length space, the measure $\nu$ is locally
finite with full support, and $\Gamma$ acts properly on $Y$ by
measure-preserving isometries with finite stabilizers. No point over
$\Sigma$ is added at finite distance.
\end{lemma}

\begin{proof}
The finite-chart arguments of \cite[Proposition 4.1 and Section 4.3]{FGSW26b}
apply verbatim, using Lemma~\ref{lem:metrican}. The assertion about $\Sigma$ follows from the
proof of Lemma~\ref{lem:metrican}.
\end{proof}

\subsection{Sobolev spaces and the Laplacian}\label{ss:function-spaces}
To prove the metric completion space $Y$ is a $\RCD$ space, we fix relevant function spaces, operators and conventions for differential inequalities.
Write $\mathcal R=\XG$ and $\mathcal S=Y\setminus\mathcal R$, and equip
$\mathcal R$ with the metric $g=(p^\circ)^*\omega$.
 Following \cite[Definitions 2.3--2.4]{HS25},
for $u\in L^2(Y,\nu)$ we define the Cheeger energy by
\[
 \operatorname{Ch}_Y(u)=
 \inf_{\substack{u_j\in\Lip_c(Y)\\u_j\to u\text{ in }L^2(Y)}}
 \liminf_{j\to\infty}\frac12\int_Y(\operatorname{lip}u_j)^2\,d\nu,
\]
where $\operatorname{lip}u_j$ is the pointwise local Lipschitz constant. We set
\[
 W^{1,2}(Y)=\{u\in L^2(Y):\operatorname{Ch}_Y(u)<\infty\},\qquad
 \|u\|_{W^{1,2}(Y)}^2=\|u\|_2^2+2\operatorname{Ch}_Y(u).
\]
The minimal relaxed gradient is denoted by $|\nabla u|$, so that
$2\operatorname{Ch}_Y(u)=\int_Y|\nabla u|^2\,d\nu$.
For an open set $G\subset Y$, a function $u\in L^2_{\mathrm{loc}}(G)$ belongs to
$W^{1,2}_{\mathrm{loc}}(G)$ if $\eta u$, extended by zero outside $G$, belongs to
$W^{1,2}(Y)$ for every $\eta\in\Lip_c(G)$. The space $W^{1,2}(G)$ consists of these
functions with finite norm
\[
 \|u\|_{W^{1,2}(G)}^2=\int_G\bigl(|u|^2+|\nabla u|^2\bigr)\,d\nu,
\]
and $W^{1,2}_0(G)$ is the closure of $\Lip_c(G)$ in this norm.

\begin{lemma}\label{lem:capacity}\cite[Lemma 4.2]{FGSW26b}
The set $Y\setminus\XG$ has locally zero $2$-capacity: on every finite chart there are Lipschitz
functions $\chi_k$ vanishing near it with
\begin{equation}\label{eq:capcut}
0\le\chi_k\le1,\qquad\chi_k\longrightarrow1\ \text{ on }\XG,\qquad\int|\nabla\chi_k|^2\,d\nu\longrightarrow0 .
\end{equation}
Restriction to $\XG$ identifies $W^{1,2}(Y)$ with the space
\[
 \left\{u\in L^2(Y):
 u|_{\XG}\in W^{1,2}_{\mathrm{loc}}(\XG),\quad
 \int_{\XG}|\nabla_g u|^2\,d\nu<\infty\right\}.
\]
Here the Sobolev space and gradient on $\XG$ are those of the smooth metric
$(p^\circ)^*\omega$. Moreover, $|\nabla u|=|\nabla_g u|$ almost everywhere on $\XG$,
$C_c^\infty(\XG)$ is dense in $W^{1,2}(Y)$, and
\[
 \operatorname{Ch}_Y(u)=\frac12\int_{\XG}|\nabla_g u|^2\,d\nu.
\]
Moreover, every $u\in W^{1,2}(Y)$ with
$|\nabla u|\le1$ almost everywhere has a $1$-Lipschitz representative on $Y$, i.e. the
\emph{Sobolev-to-Lipschitz property} holds.
\end{lemma}

\paragraph{The Laplacian and weak equations.}
By Lemma~\ref{lem:capacity}, $\operatorname{Ch}_Y$ is quadratic. Its associated
nonpositive self-adjoint Laplacian is denoted by $\Delta_Y$.
More precisely, $u\in D(\Delta_Y)$ if $u\in W^{1,2}(Y)$ and there exists $F\in L^2(Y)$ such that
\[
 \int_Y\langle \nabla u,\nabla v\rangle\,d\nu=-\int_YFv\,d\nu,
 \qquad v\in W^{1,2}(Y);
\]
we then set $\Delta_Yu=F$. The pairing $\langle \nabla u,\nabla v\rangle$ is defined by polarization
and agrees with the Riemannian inner product on $\mathcal R$.
For $s>0$, $D((-\Delta_Y)^s)$ denotes the domain of the spectral power of the
nonnegative self-adjoint operator $-\Delta_Y$, with graph norm
\[
 \bigl(\|u\|_2^2+\|(-\Delta_Y)^su\|_2^2\bigr)^{1/2}.
\]
In particular,
\[
D((-\Delta_Y)^{1/2})=W^{1,2}(Y).
\]
For $\lambda>0$ and $f\in L^2(Y)$, the resolvent
$u=(\lambda-\Delta_Y)^{-1}f$ is the unique element of $W^{1,2}(Y)$ satisfying
\[
 \lambda\int_Yuv\,d\nu+\int_Y\langle \nabla u,\nabla v\rangle\,d\nu
 =\int_Yfv\,d\nu,\qquad v\in W^{1,2}(Y).
\]
For an open set $G\subset Y$, $u\in W^{1,2}_{\mathrm{loc}}(G)$ and
$F\in L^1_{\mathrm{loc}}(G)$, the inequality $\Delta_Yu\ge F$ on $G$ means
\[
 -\int_G\langle \nabla u,\nabla\psi\rangle\,d\nu\ge\int_GF\psi\,d\nu,
 \qquad 0\le\psi\in\Lip_c(G).
\]
This notation does not require $u\in D(\Delta_Y)$. A function
$u\in W^{1,2}_{\mathrm{loc}}(G)$ is \emph{weakly harmonic} if
\[
\int_G\langle \nabla u,\nabla\psi\rangle\,d\nu=0
\]
for every $\psi\in\Lip_c(G)$.

\section{Lipschitz bounds for harmonic functions on finite charts}\label{sec:klt}
In this section and next section \S\ref{sec:local}, we obtain  local geometric estimates of the completed metric space $Y$ induced by $\Gamma$, where are preparations to prove $Y$ is $\RCD(-1,2n)$ in \S\ref{sec:global}. There are two stages for this purpose: in this section, we fix the parameter $t>0$ in the klt approximation \S\ref{ss:dlt}, and use log resolution and perturb the singular M\"onge-Amp\`ere equation to study the properties of $\omega_t$; in next section, we study $Y$ by limit the klt approximation metric $\omega_t$. 

Let us localize the argument of \cite[Sections 5 and 6]{FGSW26b} to a single finite chart
for the klt approximations $\omega_t$ of. There are two
new features when compared with \cite{FGSW26b}. The charts ramify along $B$, but the lifted cone angle is at most $2\pi$ by
\eqref{eq:liftcoef}, so the corresponding density exponents are nonpositive and only exceptional
divisors carry positive exponents.
We also replace the global resolvent of \cite{FGSW26b} by a Dirichlet problem on a pseudoconvex domain
in the chart, and this requires a little bit more works on the boundary.

\subsection{Charts, domains and the statement}\label{ss:kltsetup} Recall that we fix a projective $\bQ$-factorial dlt modification
\[
\pi\colon(X',\Delta')\longrightarrow(X,\Delta),\qquad K_{X'}+\Delta'=\pi^*(K_X+\Delta).
\]
$\pi$ can be taken to be an isomorphism over $\Xo$. Put
$D'=\lfloor\Delta'\rfloor$, then for $0<t<1/2$, the pair $(X',\Delta'_t)$ with $\Delta'_t=\Delta'-tD'$ is klt.
In
Lemma~\ref{lem:approx}, we construct a K\"ahler current $\omega_t$ associated with the pair $(X',\Delta'_t)$ and the completion of $(\Xo,\omega_t)$ is a compact $\RCD(-1,2n)$ space
homeomorphic to $X'$. 

Let $W\Subset\Xk$ be a compact subset, and let $q\colon V\to W$ be a finite chart as in
Lemma~\ref{lem:charts2}, with group $\Gamma_0$ and $V^{\circ}=q^{-1}(W\cap\Xo)$. Since
$\pi(\lfloor\Delta'\rfloor)\subset\Sigma$, the open set $U'=\pi^{-1}(W)$ lies in
$X'\setminus\lfloor\Delta'\rfloor$, where $(X',\Delta')$ is
klt. The constructions of Section~\ref{sec:cover} apply there without change: the covering
$V^{\circ}\to W\cap\Xo=U'\cap\Xo$ extends to a finite normal chart
\[
q'\colon V'\longrightarrow U',
\]
whose source is the completion of $(V^{\circ},g_t)$, with $g_t=q^*\omega_t$, over $U'$.
The set $V'\setminus V^{\circ}$ has locally zero $2$-capacity for $g_t$. We write $\nu_t$ for the measure of
$g_t$. 

Embed a neighborhood of a point $x_0\in W$ in $\bC^M$, and set
\[
W_c=\{|z-z(x_0)|^2<c\}\Subset W.
\]
An
\emph{admissible domain} is a union $D'$ of connected components of $q'^{-1}(\pi^{-1}W_c)$, where
$c$ is a regular value in the sense of Lemma~\ref{lem:lift} below. 
Then $\partial D'\cap V^{\circ}$ is smooth. By \emph{admissible data} we mean a bounded function $b$ on a
neighborhood of $\overline{D'}$ which is smooth on $V^{\circ}$ and vanishes on an open neighborhood in \(V'\) of the closed set \(\overline{D'}\setminus V^\circ\).

\begin{proposition}\label{thm:K}
Let $D'$ be an admissible domain, let $b$ be admissible boundary value, and let $h_t$ be the weakly
$g_t$-harmonic function on $D'$ with $h_t-b\in W^{1,2}_0(D';g_t)$. Then
$|\nabla h_t|_{g_t}\in L^\infty_{\mathrm{loc}}(D')$.
\end{proposition}

We do not assert uniformity in $t$. The remainder of this section is devoted to the proof. We fix $t$
and suppress it from the notation for the regularized objects.

\subsection{The orbifold and the regularization}
Let $X''\to X'$ be a log resolution of $(X',\Delta')$ which is an isomorphism over $\Xo$ and carries
an effective exceptional divisor whose negative is relatively ample. Let $T_i$ be the components of
the simple normal crossings divisor $X''\setminus\Xo$. Assign to $T_i$ the order $\ell_i$ in $\Gamma$
of a meridian around it when the image of $T_i$ in $X'$ is not contained in $\lfloor\Delta'\rfloor$, and set $\ell_i=1$
otherwise. In the first case the order is finite, because a general point of $T_i$ lies over
$X'\setminus\lfloor\Delta'\rfloor$, where the local monodromy is finite by Lemma~\ref{lem:charts2}. Let $Q$ be the
compact K\"ahler orbifold with underlying space $X''$ and isotropy of order $\ell_i$ along $T_i$, as
in \cite[Section 5.1]{FGSW26b}, and let
\[
r\colon Q\longrightarrow X'
\]
be the natural map. It identifies the complement of the divisors with $\Xo$. Let $\cE$ be the set of $r$-exceptional prime divisors.

\begin{lemma}\label{lem:lift}Let $\mathcal U=r^{-1}(U')$. There are a connected finite Galois orbifold covering
$\vartheta\colon\widetilde{\mathcal U}\to\mathcal U$ with group $\Gamma_0$ and a proper holomorphic
map $\sigma\colon\widetilde{\mathcal U}\to V'$ making the following diagram commute:
\[
\begin{tikzpicture}[>=Stealth,baseline=(current bounding box.center)]
\node (A) at (0,1.2) {$\widetilde{\mathcal U}$};
\node (B) at (3,1.2) {$V'$};
\node (C) at (0,0) {$\mathcal U$};
\node (D) at (3,0) {$U'$};
\draw[->] (A) -- node[above] {$\sigma$} (B);
\draw[->] (A) -- node[left] {$\vartheta$} (C);
\draw[->] (B) -- node[right] {$q'$} (D);
\draw[->] (C) -- node[below] {$r|_{\mathcal U}$} (D);
\end{tikzpicture}
\]
The induced coarse-space map $|\widetilde{\mathcal U}|\to V'$ has connected fibers,
and $\sigma$ restricts to an isomorphism over $V^{\circ}$. 

\end{lemma}

\begin{proof}
Put $U^{\circ}=U'\cap\Xo$ as a subset in $X'$. The inclusion map of $U^\circ$ into $X$ induces the morphism on fundamental group $\alpha\colon\pi_1(U^{\circ})\twoheadrightarrow\Gamma_0\subset\Gamma.$ Let $V^{\circ}\to U^{\circ}$ be the covering induced by the image $\Gamma_0$ of $\pi_1(U^\circ)$.

On a coordinate polydisc in $X''$ where the boundary divisor is
$\{z_1\cdots z_k=0\}$, the canonical orbifold chart of $Q$ is a covering with coordinates $w_j, 1\leq j\leq n$ such that
$$z_j=w_j^{\ell_j}\ (j\le k),\qquad z_j=w_j\ (j>k),$$
where $\mu_{l_j}$ is the group of $l_j$-th roots of unity, acting on $w_j$.
Thus adjoining a component $T_i$ with multiplicity $\ell_i$ imposes the relation
$\delta_i^{\ell_i}=1$, where $\delta_i$ is its meridian. By construction, one has
\[
\pi_1^{\mathrm{orb}}(\mathcal U)
\simeq\pi_1(U^{\circ})/
\langle\!\langle\delta_i^{\ell_i}:T_i\cap\mathcal U\ne\varnothing\rangle\!\rangle.
\]

Since $U'\cap\lfloor\Delta'\rfloor=\varnothing$, the definition of $\ell_i$ gives
$\alpha(\delta_i)^{\ell_i}=1$ for every such meridian $\delta_i$.
Hence $\alpha$ factors through a surjection
$\bar\alpha\colon\pi_1^{\mathrm{orb}}(\mathcal U)\twoheadrightarrow\Gamma_0$. The connected orbifold covering $\vartheta:\widetilde{\mathcal U}\rightarrow\mathcal U$ corresponding to $\ker\bar\alpha$ is finite and Galois,
with group $\Gamma_0$ \cite[Definition 5.1]{Br21}.
Its restriction to $U^{\circ}$ is connected, because
$\pi_1(U^{\circ})\to\pi_1^{\mathrm{orb}}(\mathcal U)$ is surjective. Note that $\alpha$ factors through $\bar\alpha$, therefore the restriction of $\vartheta$ over $U^\circ$ corresponds to $\ker\alpha$, and  coincides with the prescribed covering
$V^{\circ}\to U^{\circ}$. We remark that
the space $\widetilde{\mathcal U}$ is a smooth orbifold and it need not be a manifold.

Let $Z=|\widetilde{\mathcal U}|$ be its normal coarse analytic space. Let 
\[
Z\xrightarrow{s}S\xrightarrow{q_S}U',
\]
be the Stein factorization of the proper map $Z\to U'$. So $s$ is proper with connected fibers, $q_S$ is a finite map, and $S$ is a normal variety.
Over $U^{\circ}$ the original map is the finite covering $V^{\circ}\to U^{\circ}$,
so $s$ is an isomorphism over $q_S(U^\circ)$. Thus $S$ and $V'$ are finite normal extensions of the same
covering, and uniqueness of extension identifies $S$ with $V'$ over $U'$ \cite[Theorem 5.4]{SGA}. Composing $s$ with the coarse-space map of orbifold $\widetilde{\mathcal{U}}$ gives the desired $\sigma$ and the stated properties.
The deck action extends to $V'$ by normality, and the  Stein factorization
makes $\sigma$ equivariant with respect to $\Gamma_0$.
\end{proof}

We shall perturb the M\"onge-Amp\`ere equation on an obrifold, so
define the following domain  $\mathcal A=\sigma^{-1}(D')\Subset\widetilde{\mathcal U}$ through the map $\sigma$. The function
\[
\Psi=|z-z(x_0)|^2\circ\pi\circ q'\circ\sigma
\]
is smooth and plurisubharmonic in the orbifold charts. By Sard's theorem, for almost every $c$
the domain $\mathcal A=\sigma^{-1}(D')$ has smooth boundary, and its Levi form is semipositive because
$\ddc\Psi\ge0$. 

Fix an orbifold K\"ahler form $\beta$ on $Q$ and defining sections $s_i$ of the divisors $T_i$, with Hermitian metrics $h_i$ such that
\[
 |s_i|_{h_i}^2\le e^{-2},\qquad
 \ddc\log |s_i|_{h_i}^2=[T_i]-\Theta_i.
\]
Let
$\alpha=r^*\theta_t$, a smooth semipositive form in a big class. As in \cite[(5.1)]{FGSW26b}, relative
ampleness of the log resolution and standard Kodaira type lemma gives
\begin{equation}\label{eq:kodaira}
\begin{gathered}
\psi=\psi_0+\sum_{E\in\cE}b_E\log|s_E|_{h_E}^2,\quad b_E>0,\\
\alpha+\ddc\psi\ge c\,\beta\ \text{ off }\bigcup_{E\in\cE}E,
\end{gathered}
\end{equation}
with $\psi_0$ smooth. For a smooth positive orbifold volume form $\Omega_0$,
\begin{equation}\label{eq:Qmeasure}
\begin{gathered}
r^*\Omega_t=e^{F}\prod_i|s_i|_{h_i}^{2a_i}\,\Omega_0,\qquad a_i>-1,\\
\{i:a_i>0\}\subset\{i:T_i\in\cE\},
\end{gathered}
\end{equation}
with $F$ is smooth in the orbifold charts. Recall that $\cE$ be the set of $r$-exceptional divisors. Indeed, the pair $(X',\Delta'_t)$ is klt, and the map $z=w^{\ell}$ transforms a density
exponent $a$ into $\ell(a+1)-1$. Along the strict transform of $B_i$ this gives $e_i(1-b_i)-1\le0$ by
\eqref{eq:liftcoef}, and along the strict transform of $\lfloor\Delta'\rfloor$ it gives $t-1<0$. For
$0<\epsilon<<1$, put $\alpha_\epsilon=\alpha+\epsilon\beta$ and let $\omega_\epsilon=\alpha_\epsilon+\ddc u_\epsilon>0$ solve the perturbed equation below
\begin{equation}\label{eq:Qeq}
\omega_\epsilon^n=e^{u_\epsilon+F}\prod_i(|s_i|_{h_i}^2+\epsilon)^{a_i}\,\Omega_0 .
\end{equation}

The following potential estimate and partial $C^2$ estimate are well-known.
\begin{lemma}\cite{GSS26}\label{lem:Qbounds} For each $E\in\cE$, set $v_E=-\log(|s_E|_{h_E}^2+\eta_\epsilon), \eta_\epsilon=e^{-1/\epsilon}$. Then there
are $p>1$ and $C$ independent of $\epsilon$ such that
\begin{equation}\label{eq:Qbounds}
\begin{gathered}
\|u_\epsilon\|_\infty\le C,\qquad\Bigl\|\frac{\omega_\epsilon^n}{\beta^n}\Bigr\|_{L^p(\beta^n)}\le C,\\
\log(1+\tr_{\omega_\epsilon}\beta)\le C\Bigl(1+\sum_{E\in\cE}v_E\Bigr).
\end{gathered}
\end{equation}
Moreover, $\omega_\epsilon\to r^*\omega_t$ locally smoothly on $\Xo$.
\end{lemma}

The choice of $\eta_\epsilon$ in $v_E$ is not crucial, and we find this choice is convenient in next lemma.

\subsection{Ricci entropy and the trace moment}
Let $\rho_\epsilon\ge0$ be the negative part of the smallest eigenvalue of $\Ric(\omega_\epsilon)$
with respect to $\omega_\epsilon$, and set 
$$\tau_\epsilon=\tr_{\omega_\epsilon}\alpha,\quad\mu_\epsilon=\omega_\epsilon^n/n!,\quad S_\epsilon=\tr_{\omega_\epsilon}\beta.$$
\begin{lemma}\label{lem:entropy}
The following estimates hold with constants independent of $\epsilon$:
\begin{align}
&\int_Q\rho_\epsilon\log(1+\rho_\epsilon)\,d\mu_\epsilon\le C,\label{eq:ricent}\\
&\int_Q\tau_\epsilon\bigl(1+\log^2(1+\tau_\epsilon)\bigr)\,d\mu_\epsilon\le C.\label{eq:trent}
\end{align}
\end{lemma}

\begin{proof}
Since $u_\epsilon$ is uniformly bounded, the orbifold Stokes theorem and the Poincar\'e--Lelong
formula bound the first logarithmic moments of all mixed products, as in \cite[(5.7)]{FGSW26b}:
\begin{equation}\label{eq:firstmoment}
\begin{gathered}
\int_Q\bigl(-\log |s_k|_{h_k}^2\bigr)\,\gamma\wedge\omega_\epsilon^{j}\wedge\beta^{n-1-j}\le C,\\
0\le j\le n-1,\qquad \gamma\in\{\alpha,\beta\}.
\end{gathered}
\end{equation}

Estimate \eqref{eq:ricent} is proved in \cite[Proposition 5.2]{FGSW26b}. 
Since the terms with $a_i\le0$ have the
favorable sign, \eqref{eq:Qeq} gives
\begin{align*}
\Ric(\omega_\epsilon)\ &\ge\ -\omega_\epsilon-C\beta-\sum_{a_i>0}a_i\,P_{i,\epsilon},\\
P_{i,\epsilon}&=\ddc\log(|s_i|_{h_i}^2+\epsilon)+\frac{|s_i|_{h_i}^2}{|s_i|_{h_i}^2+\epsilon}\Theta_i.
\end{align*}
By the inequality of $\Ric(\omega_\epsilon)$ above,
\[
\rho_\epsilon\le{R}_\epsilon:=1+CS_\epsilon+\sum_{a_i>0}a_i\tr_{\omega_\epsilon}P_{i,\epsilon},
\]
and Lemma~\ref{lem:Qbounds}, combined with $0\le P_{i,\epsilon}\le C|s_i|_{h_i}^{-2}\beta$ off $T_i$, gives
\[
\log(1+{R}_\epsilon)\le C(1+\sum_{E\in\cE}\bigl(-\log |s_E|_{h_E}^2\bigr)).
\]
A second
integration by parts gives, for $T_i,T_k\in\cE$,
\[
\begin{aligned}
\int_Q\bigl(-\log |s_k|_{h_k}^2\bigr)\,P_{i,\epsilon}\wedge\omega_\epsilon^{n-1}
&\le C+C\,1_{i=k}\,|\log\epsilon|\int_{T_k}\alpha_\epsilon^{n-1},\\
\int_{T_k}\alpha_\epsilon^{n-1}&\le C\epsilon ,
\end{aligned}
\]
where the last inequality follows because $\alpha$ is pulled back from $X'$ and $r(T_k)$ has dimension
at most $n-2$. Together with \eqref{eq:firstmoment} and the $L^p$ bound for the density, this gives
\[
\int{R}_\epsilon\log(1+{R}_\epsilon)\,d\mu_\epsilon\le C(1+\epsilon|\log\epsilon|).
\]

We turn to \eqref{eq:trent}. Since
$\tau_\epsilon\le CS_\epsilon$ and $\tau_\epsilon\,\omega_\epsilon^n=n\,\alpha\wedge\omega_\epsilon^{n-1}$,
Lemma~\ref{lem:Qbounds} reduces the desired estimate to
\begin{equation}\label{eq:vsquare}
\int_Qv_E^2\,\alpha\wedge\omega_\epsilon^{n-1}\le C\qquad(E\in\cE).
\end{equation}
Write $v=v_E$ and $\eta=\eta_\epsilon$, and set
\[
P=\ddc\log(|s_E|_{h_E}^2+\eta)+\frac{|s_E|_{h_E}^2}{|s_E|_{h_E}^2+\eta}\Theta_E\ge0.
\]
Then $0\le v\le1/\epsilon$ and
\[
\ddc(v^2)=-2vP+2v\frac{|s_E|_{h_E}^2}{|s_E|_{h_E}^2+\eta}\Theta_E+2\,dv\wedge d^cv .
\]
For $\Xi_j=\alpha\wedge\omega_\epsilon^{j}\wedge\alpha_\epsilon^{n-2-j}$, $0\le j\le n-2$, the
regularized Poincar\'e--Lelong identity gives
\[
\begin{gathered}
\int_QP\wedge\Xi_j=[E]\cdot[\Xi_j]-\int_Q\frac{\eta}{|s_E|_{h_E}^2+\eta}\,\Theta_E\wedge\Xi_j,\\
[E]\cdot[\Xi_j]=[E]\cdot[\alpha]\cdot[\alpha_\epsilon]^{n-2}=O(\epsilon),
\end{gathered}
\]
where the second estimate again follows from exceptionality of $E$. The bounds
\[
 \frac{\epsilon^{-1}\eta}{|s_E|_{h_E}^2+\eta}\le C(1+v),\qquad
 v\le-\log |s_E|_{h_E}^2
\]
and \eqref{eq:firstmoment} give
\[
\begin{aligned}
\int_Qv\,P\wedge\Xi_j
&\le\epsilon^{-1}\int_QP\wedge\Xi_j\\
&\le C+C\int_Q(1+v)\,\beta\wedge\Xi_j\le C .
\end{aligned}
\]
The integral of $\ddc(v^2)\wedge\Xi_j$ vanishes. The last inequality and \eqref{eq:firstmoment} bound
its negative part, and hence also its total variation. Finally,
\[
\begin{aligned}
\int_Qv^2\,\alpha\wedge\omega_\epsilon^{n-1}
&=\int_Qv^2\,\alpha\wedge\alpha_\epsilon^{n-1}\\
&\quad+\sum_{j=0}^{n-2}\int_Qu_\epsilon\,\ddc(v^2)\wedge\Xi_j\le C ,
\end{aligned}
\]
where the first term is bounded because $\bigl(\log |s_E|_{h_E}^2\bigr)^2$ is integrable for a smooth volume form.
\end{proof}

\subsection{The Dirichlet problem on the regularized chart} We retain the notation of Proposition ~\ref{thm:K}. Let $D'$, $b$ be as admissible domain and the boundary function,  and $\mathcal A=\sigma^{-1}(D')$ a domain of the orbifold $\widetilde{\mathcal{U}}$ as in
Lemma~\ref{lem:lift}. The function $\widetilde b=b\circ\sigma$ is smooth
in the orbifold charts near $\overline{\mathcal A}$ and vanishes near every divisor. By abusing of notation, we use the same letters
for the pull-backs of $\omega_\epsilon$ and the pull-backs of the functions above to $\widetilde{\mathcal U}$. 

\begin{lemma}\label{lem:loggrad}
Let $h_\epsilon$
be the $\omega_\epsilon$-harmonic function on $\mathcal A$ with $h_\epsilon=\widetilde b$ on
$\partial\mathcal A$, and put
\[
\mathscr B_\epsilon=(\Hess h_\epsilon)^{J},\qquad F_\epsilon=\log\bigl(1+|\nabla h_\epsilon|^2\bigr),
\]
where $(\cdot)^J$ is the $J$-invariant part of the real Hessian. Then the following estimates hold
\begin{equation}\label{eq:unif}
\|h_\epsilon\|_\infty\le\|b\|_\infty,\qquad
\int_{\mathcal A}\bigl(|\nabla h_\epsilon|^2+|\mathscr B_\epsilon|^2\bigr)\,d\mu_\epsilon\le C,
\end{equation}
where $C$ is independent of $\epsilon$. Moreover, for every smooth function $\zeta_0$ with compact support in $W_c$ and its pull back
$\zeta=\zeta_0\circ\pi\circ q'\circ\sigma$,
\begin{equation}\label{eq:loggrad}
\int_{\mathcal A}\zeta^2\,|\nabla F_\epsilon|^2\,d\mu_\epsilon\le C_\zeta .
\end{equation}
\end{lemma}

\begin{proof}
The maximum principle gives $\|h_\epsilon\|_\infty\le\|b\|_\infty$. Since $h_\epsilon$ and $\tilde b$ has the same boundary value, energy minimization gives
\[
\int|\nabla h_\epsilon|^2\le\int|\nabla\widetilde b|^2,
\]
and the right-hand side is finite because
$\nabla\widetilde b$ is supported in a compact set away from the divisors, where the metrics $\omega_\epsilon$
converge smoothly. Set $f_\epsilon=h_\epsilon-\widetilde b$, then $f_\epsilon=0$ on
$\partial\mathcal A$ and
\[
\Delta_\epsilon f_\epsilon=-\Delta_\epsilon\widetilde b.
\]
For
$\xi=\ddc f_\epsilon$ the orbifold Stokes theorem gives
\[
\begin{aligned}
\int_{\mathcal A}\bigl((\tr_{\omega_\epsilon}\xi)^2-|\xi|^2\bigr)\,\omega_\epsilon^n
&=n(n-1)\int_{\mathcal A}\xi^2\wedge\omega_\epsilon^{n-2}\\
&=n(n-1)\int_{\partial\mathcal A}d^cf_\epsilon\wedge\ddc f_\epsilon\wedge\omega_\epsilon^{n-2}\ \ge0 .
\end{aligned}
\]
Indeed, on the boundary we have $df_\epsilon={\kappa_\epsilon}\,d\Psi$ for a function ${\kappa_\epsilon}$. Therefore the boundary integrand is
${\kappa_\epsilon}^2\,d^c\Psi\wedge\ddc\Psi\wedge\omega_\epsilon^{n-2}$, which is non-negative. Hence
\[
\int|\mathscr B(f_\epsilon)|^2\le C\int|\Delta_\epsilon\widetilde b|^2\le C,
\]
for some constant $C$ independent of $\epsilon$. This proves
\eqref{eq:unif}.

Let us record the following inequality for the harmonic function $h_\epsilon$ from
\cite[(6.8)]{FGSW26b}
 
\[
\Delta_\epsilon(1+F_\epsilon)^2\ \ge\ |\nabla F_\epsilon|^2-C|\mathscr B_\epsilon|^2
-C(1+F_\epsilon)(1+\rho_\epsilon).
\]
Using test function $\zeta^2$ and integrating by parts gives
\[
\begin{aligned}
 \int_{\mathcal A}\zeta^2|\nabla F_\epsilon|^2\,d\mu_\epsilon
 &\le\int_{\mathcal A}(1+F_\epsilon)^2\Delta_\epsilon(\zeta^2)\,d\mu_\epsilon\\
 &\quad+C\int_{\mathcal A}\zeta^2|\mathscr B_\epsilon|^2\,d\mu_\epsilon\\
 &\quad+C\int_{\mathcal A}\zeta^2(1+F_\epsilon)(1+\rho_\epsilon)\,d\mu_\epsilon.
\end{aligned}
\]
The form $\ddc\zeta_0^2$ is bounded by a multiple of $\theta_t$, so $|\Delta_\epsilon(\zeta^2)|\le C_\zeta\tau_\epsilon,$ where we recall that $\tau_\epsilon=\tr_{\omega_\epsilon}\alpha$ and $\alpha=r^*\theta_t$.
Consequently,
\[
\begin{aligned}
 \int_{\mathcal A}\zeta^2|\nabla F_\epsilon|^2\,d\mu_\epsilon
 &\le C_\zeta\int_{\mathcal A}\tau_\epsilon(1+F_\epsilon)^2\,d\mu_\epsilon\\
 &\quad+C\int_{\mathcal A}\zeta^2
 \bigl(|\mathscr B_\epsilon|^2+(1+F_\epsilon)(1+\rho_\epsilon)\bigr)\,d\mu_\epsilon.
\end{aligned}
\]
We now apply the elementary inequalities to the RHS of the above inequality
\[
\begin{aligned}
 \tau_\epsilon(1+F_\epsilon)^2
 &\le Ce^{F_\epsilon}
   +C\tau_\epsilon\bigl(1+\log^2(1+\tau_\epsilon)\bigr),\\
 \rho_\epsilon F_\epsilon
 &\le\rho_\epsilon\log(1+\rho_\epsilon)+e^{F_\epsilon}.
\end{aligned}
\]
The first follows by considering separately $\tau_\epsilon\le e^{F_\epsilon/2}$ and its complement. Moreover,
\[
\int_{\mathcal A}e^{F_\epsilon}\,d\mu_\epsilon=\mu_\epsilon(\mathcal A)+\int_{\mathcal A}|\nabla h_\epsilon|^2\,d\mu_\epsilon\le C,
\]
so the estimates \eqref{eq:ricent}, \eqref{eq:trent} and \eqref{eq:unif} give \eqref{eq:loggrad}.
\end{proof}

\subsection{Proof of Proposition~\ref{thm:K}} Firstly, we claim that for each fixed $t$, the sequence of $\omega_\epsilon$ weakly harmonic function $u_\epsilon$ in Lemma ~\ref{lem:loggrad} converge to $h_t$.
The uniform $C^0$ bound Lemma~\ref{lem:Qbounds}, and compactness of harmonic functions show that a
subsequence of $h_\epsilon$ converges smoothly on compact subsets of $D'\cap V^{\circ}$ to a bounded
$g_t$-harmonic function $h_*$. Moreover $h_*$ has  finite energy by  \eqref{eq:unif}. The truncation argument, using cut-off functions, show that $h_*$ is indeed weakly
harmonic on $D'$. The vanishing of $h_\epsilon-\tilde b$ on the boundary yields  $h_*-b\in W^{1,2}_0(D';g_t)$.
Thus $h_*=h_t$. Now put $$F=\log(1+|\nabla h_t|^2)\quad \textnormal{and} \quad\mathscr B=(\Hess h_t)^J,$$ Fatou's lemma,
\eqref{eq:unif} and \eqref{eq:loggrad} give
\begin{equation}\label{eq:limitl}
\int_{D'}\bigl(e^{F}+|\mathscr B|^2\bigr)\,d\nu_t<\infty,\qquad
\int_{D'}\zeta^2|\nabla F|^2\,d\nu_t<\infty .
\end{equation}

We now argue as in \cite[Proposition 6.5]{FGSW26b} to get the gradient bound of $|\nabla h_t|$. On the smooth set $D'\cap V^{\circ}$, we obtain
\begin{equation}\label{eq:F}
\Delta F\ \ge\ -C-Ce^{-F/2}|\mathscr B||\nabla F|-Ce^{-F}|\mathscr B|^2 .
\end{equation}
Let $\chi_j$ be the cut-offs for $V'\setminus V^{\circ}$ as in \eqref{eq:capcut}, and set the one variable function
\[
\Phi_R(s)=\frac{e^{s}}{1+e^{s}/R},\qquad\Phi_R^2=e^{s}\Phi_R' .
\]
The function $\zeta$ of Lemma~\ref{lem:loggrad}, regarded on $D'$, has $|\nabla\zeta|_{g_t}$ bounded by
the Schwarz estimate \eqref{eq:schwarzt}. Testing the inequality \eqref{eq:F} with $\zeta^2\chi_j\Phi_R(F)$ and integration by part give
\[
\begin{aligned}
\frac12\int\zeta^2\chi_j\Phi_R'(F)|\nabla F|^2\,d\nu_t
&\le C\int\bigl((\zeta^2+|\nabla\zeta|^2)e^{F}+\zeta^2|\mathscr B|^2\bigr)\,d\nu_t\\
&\quad+R\,\|\nabla\chi_j\|_2\,\|\zeta^2\nabla F\|_2 .
\end{aligned}
\]
First let $j\to\infty$, and then let $R\to\infty$. By \eqref{eq:limitl} and monotone convergence, we obtain 
\[
\int\zeta^2e^{F}|\nabla F|^2\,d\nu_t<\infty,
\]
that is,
\[
w=e^{F/2}=(1+|\nabla h_t|^2)^{1/2}\in W^{1,2}_{\mathrm{loc}}(D').
\]
Pointwise computation also shows  $\Delta w\ge-w$ on $D'\cap V^{\circ}$, and the finite local
energy, combined with cut-off functions, extends this inequality weakly across $V'\setminus V^{\circ}$.

For the finite map $q'|_{D'}\colon D'\to G$, where $G=\pi^{-1}(W_c)$, we define the \emph{sheet norm} of $w$ of the regular part of $G$ as:
\begin{equation}\label{eq:sheet}
\cH_w(x)=\Bigl(\sum_{q'(y)=x}|w(y)|^2\Bigr)^{1/2},\qquad
|\nabla\cH_w|^2\le\sum_{q'(y)=x}|\nabla w(y)|^2 .
\end{equation}
For every relatively compact
open set $G_0\Subset G$, finiteness of $q'$ and \eqref{eq:sheet} give
\[
\begin{aligned}
 \int_{G_0}\cH_w^2\,d\mu_t
 &=\int_{D'\cap q'^{-1}(G_0)}w^2\,d\nu_t<\infty,\\
 \int_{G_0}|\nabla\cH_w|^2\,d\mu_t
 &\le\int_{D'\cap q'^{-1}(G_0)}|\nabla w|^2\,d\nu_t<\infty.
\end{aligned}
\]
 On an evenly covered open subset of $G\cap\Xo$, the inequality
$\Delta w\ge-w$ and \eqref{eq:sheet} yield
 $$\Delta\cH_w\ge-\cH_w.$$ Again $\cH_w\in W^{1,2}_{\mathrm{loc}}(G)$ extends $\Delta\cH_w\ge-\cH_w$ to $G$ across the singular set.
Then $L^2$ mean-value inequality \cite{AGS15,St95} and volume doubling yield that
\[
 \operatorname*{ess\,sup}_{B(x,r)}\cH_w^2
 \le\frac{C_n}{\mathfrak m(B(x,2r))}
      \int_{B(x,2r)}\cH_w^2\,d\mathfrak m.
\]
 It shows that $\cH_w$ is locally
bounded on $G$. Finally, $w(y)\le\cH_w(q'(y))$ by definition, so
$w\in L^\infty_{\mathrm{loc}}(D')$, as required.
\qed
\section{Local estimates for the twisted K\"ahler--Einstein metric}\label{sec:local} In this section, we  retain the notation of section \S\ref{sec:klt}, and continue to obtain  local geometric estimates of the completed metric space $Y$ induced by $\Gamma$, (Proposition \ref{prop:PIQL}), which are local analogs of \cite[]{FGSW26b}. These local estimates will be used in next section \S\ref{sec:global} to prove that $Y$ is  $\RCD(-1,2n)$. Recall that $Y$ is mapped to $\Xk$, and no points over the non-klt locus $\Sigma$ is added at finite distance. This is main reason we have to localize the argument of \cite[]{FGSW26b}, away from $\Sigma$.
 
Fix $W\Subset\Xk$ and a finite chart $q\colon V\to W$ as in
Lemma~\ref{lem:charts2}, with $V^{\circ}=q^{-1}(W\cap\Xo)$, $g=q^*\omega$ on $V^{\circ}$, and $\nu$ the
measure on $Y$. Sobolev spaces and weak harmonicity are understood as in
\S\ref{ss:function-spaces}.

\subsection{The Hessian of harmonic functions}
In this subsection, we prove the $L^2$ hessian estimate of a weakly harmonic function $h\in W^{1,2}_{\rm{loc}}$ on $Y$.
\begin{proposition}\label{prop:hess}
Let $G\subset Y$ be open and let $h\in W^{1,2}_{\mathrm{loc}}(G)$ be weakly harmonic. Then
$\Hess h\in L^2_{\mathrm{loc}}(G)$ on the regular locus, and $|\nabla h|\in W^{1,2}_{\mathrm{loc}}(G)$ with
$\bigl|\nabla|\nabla h|\bigr|\le|\Hess h|$ almost everywhere.
\end{proposition}

To prove this, the idea is to approximate $h$ by a sequence of $g_t$ harmonic functions $h_t$ and reduce such an estimate to $h_t$.
For each fixed $t$, we use Proposition~\ref{thm:K} qualitatively. We retain the notation $q'\colon V'\to\pi^{-1}(W)$, $g_t$, $\nu_t$ from
\S\ref{ss:kltsetup}.

\begin{lemma}\label{lem:unifhess}
Let $\zeta_W$ be a smooth function with compact support in an open set $W_1\subset W$, let $D'$ be a
union of connected components of $q'^{-1}(\pi^{-1}W_1)$, and put $\zeta=\zeta_W\circ\pi\circ q'$ on
$D'$. There is $C_\zeta$, independent of $t\in(0,\frac12]$, such that every weakly $g_t$-harmonic
function $u\in W^{1,2}(D')$ with $|\nabla u|_{g_t}\in L^\infty_{\mathrm{loc}}(D')$ satisfies
\begin{equation}\label{eq:unifhess}
\int_{D'}\zeta^2|\Hess_{g_t}u|^2\,d\nu_t\le C_\zeta\int_{D'}|\nabla u|^2_{g_t}\,d\nu_t .
\end{equation}
\end{lemma}

\begin{proof}
Since $\zeta_W$ is smooth in an ambient embedding, $|\nabla\zeta|^2_{g_t}\le C\tr_{\omega_t}\pi^*\theta_{\FS}$,
which is bounded on $\pi^{-1}(W)\cap\Xo$ independently of $t$ by \eqref{eq:schwarzt}. On $V^{\circ}$
the function $u$ is smooth and $\Ric(g_t)\ge-g_t$, so
\[
\tfrac12\Delta|\nabla u|^2\ \ge\ |\Hess u|^2-|\nabla u|^2,\qquad\bigl|\nabla|\nabla u|^2\bigr|\le2|\nabla u||\Hess u| .
\]
Let $\chi_k$ be capacity cut-offs for $V'\setminus V^{\circ}$ and $g_t$, as in \eqref{eq:capcut}.
Multiply by $\zeta^2\chi_k^2$ and integrate by parts on $V^{\circ}$. Young's inequality gives
\[
\begin{aligned}
\tfrac12\int\zeta^2\chi_k^2|\Hess u|^2\,d\nu_t
&\le\int\bigl(\zeta^2+4|\nabla\zeta|^2\bigr)|\nabla u|^2\,d\nu_t\\
&\quad+4\,\|\nabla u\|^2_{L^\infty(\Supp\zeta)}\int\zeta^2|\nabla\chi_k|^2\,d\nu_t .
\end{aligned}
\]
The supremum is finite by assumption, because $\Supp\zeta$ is compact in $D'$. Letting
$k\to\infty$ proves the estimate.
\end{proof}

\begin{proof}[Proof of Proposition~\ref{prop:hess}]
The statement is local. Let $y_0\in G$ and let $W_c$ be a small ambient ball about $q(y_0)$ as in
\S\ref{ss:kltsetup}, with $c$ admissible. Let $D$ be the connected component of $q^{-1}(W_c)$
containing $y_0$ for sufficiently small $c$, $\overline D\subset G$. The corresponding admissible domain
$D'\subset V'$ has $D'\cap V^{\circ}=D\cap V^{\circ}$, and $\partial D\cap V^{\circ}$ is smooth. Let
$\zeta$ be as in Lemma~\ref{lem:unifhess} with $\Supp\zeta_W\subset W_c$.

Let $b$ be a bounded function on a neighborhood of $\overline D$
which is smooth on $V^{\circ}$ and vanishes near $\overline D\setminus V^{\circ}$. Let $h_t$ be the weakly
$g_t$-harmonic function on $D'$ with $h_t-b\in W^{1,2}_0(D';g_t)$. It is locally Lipschitz
by Proposition~\ref{thm:K}. Let $h_b$ be
the weakly $g$-harmonic function on $D$ with $h_b-b\in W^{1,2}_0(D;g)$. The maximum
principle and energy minimization give
\[
\begin{gathered}
\|h_t\|_\infty\le\|b\|_\infty,\qquad\\
\int_{D'}|\nabla h_t|^2_{g_t}\,d\nu_t\le\int_{D}|\nabla b|^2_{g_t}\,d\nu_t
\longrightarrow\int_D|\nabla b|^2_g\,d\nu\quad(t\to0),
\end{gathered}
\]
since $\nabla b$ is supported in a compact subset of $V^{\circ}$, where $g_t\to g$ smoothly by
\eqref{eq:decr}. Interior elliptic estimates give a sequence $t_i\to0$ along which $h_{t_i}$
converges smoothly on compact subsets of $D\cap V^{\circ}$ to a bounded $g$-harmonic function $h_*$
of finite energy. So $h_*$ is weakly harmonic on $D$.

As in the proof of Proposition~\ref{thm:K}, the boundary values pass to the limit, so
$h_*-b\in W^{1,2}_0(D;g)$ and $h_*=h_b$ by uniqueness. Lemma~\ref{lem:unifhess} and Fatou's lemma
on $D\cap V^{\circ}$ now give
\begin{equation}\label{eq:hessG}
\begin{aligned}
\int_D\zeta^2|\Hess_gh_b|^2\,d\nu
&\le\liminf_{i\to\infty}\int_{D'}\zeta^2|\Hess_{g_{t_i}}h_{t_i}|^2\,d\nu_{t_i}\\
&\le C_\zeta\int_D|\nabla b|_g^2\,d\nu .
\end{aligned}
\end{equation}

Choose functions $b_j$ of the type considered above such that $b_j\to h$ in $W^{1,2}(D)$.
Since $h$ is weakly harmonic, $h_{b_j}-h$ minimizes the energy among functions with boundary
values $b_j-h$, so $h_{b_j}\to h$ in energy. Applying \eqref{eq:hessG} to $b_j-b_k$ shows that
$\zeta\Hess h_{b_j}$ is a Cauchy sequence in $L^2$, with limit $\zeta\Hess h$. Consequently,
\[
\int_D\zeta^2|\Hess h|^2\,d\nu\le C_\zeta\int_D|\nabla h|^2\,d\nu.
\]

Since $h\in W^{1,2}_{\mathrm{loc}}(G)$, we have $|\nabla h|\in L^2_{\mathrm{loc}}(G)$.
On the regular locus, Kato's inequality gives $\bigl|\nabla|\nabla h|\bigr|\le|\Hess h|$.
For each $\eta\in\Lip_c(G)$, extend $\eta|\nabla h|$ by zero outside $G$. Both this function and its
weak gradient on the regular locus lie in $L^2$, because
\[
|\nabla(\eta|\nabla h|)|\le |\nabla\eta|\,|\nabla h|+|\eta|\,|\Hess h|.
\]
The Sobolev identification in Lemma~\ref{lem:capacity} therefore gives
$\eta|\nabla h|\in W^{1,2}(Y)$. As $\eta$ is arbitrary, this proves
$|\nabla h|\in W^{1,2}_{\mathrm{loc}}(G)$, with the asserted gradient bound.
\end{proof}

\subsection{The gradient estimate}In this subsection, we prove a version of gradient estimate of weakly harmonic functions on $Y$. This estimate is automatic once the property $\RCD$ is established, and here we use the averaging trick through group action and reduce the estimate to the base, where the property $\RCD$ is proved in Theorem \ref{thm:A}.

Let $K\subset\Xk$ be compact set. Pick finitely many open sets
$W_1,\dots,W_m\Subset\Xk$ covering $K$ such that the restriction of $\varpi$ to each connected
component of $\varpi^{-1}(W_a)$ is a finite chart over $W_a$. This is possible by Lemma~\ref{lem:charts2}.   Let ${d}_K$ be the maximum of these finitely many chart degrees, where the degree is the number of sheets
over $W_a\cap\Xo$.
Since the metric topology of $\Xk$ agrees with the complex analytic topology, there is sufficiently small
$r_K<<1$ such that every ball $B(x,64r_K)$,
$x\in K$, lies in some $W_a$. 

Pick a point $y\in Y$ and put $x=\varpi(y)\in K$. Fix a constant $0<\rho\le16r_K$, and let
$Y_\rho(y)$ be the connected component of $\varpi^{-1}(B(x,\rho))$ containing $y$. Then we have the following comparison of domains
\begin{equation}\label{eq:Yrho}
B_Y(y,\rho)\subset Y_\rho(y)\subset B_Y(y,7{d}_K\rho),\qquad
\mu(B(x,\rho))\le\nu(Y_\rho(y))\le{d}_K\,\mu(B(x,\rho)).
\end{equation}
Indeed, the first inclusion follows from $Y$ is a length space and $\varpi$ is $1$-Lipschitz, and the second inclusion
follows from the control of distance on by the degree, c.f. \eqref{eq:diam}. 

Now we follow the argument of \cite[Proposition 6.5]{FGSW26b}, applied on one finite chart, to prove a mean value inequality of the gradient of weakly harmonic function. This follows from an averaging trick and the $\RCD$ property of the base space $\hat X$.\begin{lemma}\label{lem:harmgrad}
Let $y$, $x$ and $\rho\le8r_K$ be as above, and let $h\in W^{1,2}(Y_{2\rho}(y))$ be weakly harmonic.
Then
\begin{equation}\label{eq:harmgrad}
\operatorname*{ess\,sup}_{Y_{2\rho}(y)\cap\varpi^{-1}(B(x,\rho))}|\nabla h|^2
\ \le\ \frac{C_n}{\mu(B(x,2\rho))}\int_{Y_{2\rho}(y)}|\nabla h|^2\,d\nu ,
\end{equation}
with $C_n$ depending only on $n$.
\end{lemma}

\begin{proof}
For $x'\in B(x,2\rho)\cap\Xo$, let $e_h(x')$ be the sum of the squared gradient norms
over the fiber:
\[
e_h(x')=\sum_{y'\in Y_{2\rho}(y),\ \varpi(y')=x'}|\nabla h(y')|^2,\qquad
w_\delta=(\delta+e_h)^{1/2},\quad\delta>0 .
\]
Poinwise calculation, using Bochner's formula and $\Ric\ge-g$, yield that
\begin{equation}\label{eq:subsol}
\Delta w_\delta\ge-w_\delta\quad\text{on }B(x,2\rho)\cap\Xo .
\end{equation}
By Proposition~\ref{prop:hess}, $\int|\nabla w_\delta|^2\,d\mu\le\int|\Hess h|^2\,d\nu$ is finite over
every ball ${B}'\Subset B(x,2\rho)$. Thus $w_\delta\in W^{1,2}_{\mathrm{loc}}(B(x,2\rho))$. Then stardard truncation argument, using cut-off functions $\chi_j$ yield \eqref{eq:subsol}
holds weakly on $B(x,2\rho)$.

The base is $\RCD(-1,2n)$ and $2\rho\le1$. Applying the averaging trick established in the proof of
Proposition~\ref{thm:K} gives
\[
\sup_{B(x,\rho)}w_\delta^2\le C_n\,\mu(B(x,2\rho))^{-1}\int_{B(x,2\rho)}w_\delta^2\,d\mu.
\]
Let $\delta\to0$ and use $|\nabla h(y')|^2\le e_h(\varpi(y'))$ and
$\int_{B(x,2\rho)}e_h\,d\mu=\int_{Y_{2\rho}(y)}|\nabla h|^2\,d\nu$.
\end{proof}

\subsection{Doubling, Poincar\'e and harmonic Lipschitz estimates}

\begin{proposition}\label{prop:PIQL}
There are $C_K,\lambda_K\ge1$, depending only on $n$ and ${d}_K$, and $r_K'>0$ such that for
$y\in\varpi^{-1}(K)$ and $0<r\le r_K'$, it holds that
\begin{enumerate}[label=\textup{(\roman*)}]
\item $\nu(B_Y(y,2r))\le C_K\,\nu(B_Y(y,r))$,
\item The inequality
\[
\displaystyle\int_{B_Y(y,r)}|u-u_{B_Y(y,r)}|^2\,d\nu\le C_Kr^2\int_{B_Y(y,\lambda_Kr)}|\nabla u|^2\,d\nu
\]
holds for $u\in W^{1,2}(B_Y(y,\lambda_Kr))$,
\item every weakly harmonic $h$ on $B_Y(y,\lambda_Kr)$ satisfies
\[
\operatorname*{ess\,sup}_{B_Y(y,r)}|\nabla h|\le\frac{C_K}{r\,\nu(B_Y(y,\lambda_Kr))}\int_{B_Y(y,\lambda_Kr)}|h|\,d\nu .
\]
\end{enumerate}
\end{proposition}

\begin{proof}
Let $x=\varpi(y)$. By \eqref{eq:Yrho}, we obtain
\[
\nu(B_Y(y,2r))\le{d}_K\,\mu(B(x,2r)),\qquad
\nu(B_Y(y,r))\ge\nu\bigl(Y_{r/(7{d}_K)}(y)\bigr)\ge\mu\bigl(B(x,r/(7{d}_K))\bigr),
\]
and (i) follows from volume doubling on the base.

For (ii), let $\Omega=Y_{8r}(y)\subset B_Y(y,56{d}_K r)$ be the connected component of $\varpi^{-1}(B(x,8r))$ and let $h$ be the harmonic replacement
of $u$ in $\Omega$, so $u-h\in W^{1,2}_0(\Omega)$ and $\int_\Omega|\nabla h|^2\le\int_\Omega|\nabla u|^2$. Now we apply the averaging trick to $u-h$, the
sheet norm \eqref{eq:sheet} of $u-h$ lies in $W^{1,2}_0(B(x,8r))$. The Dirichlet--Poincar\'e inequality on the base, valid since
$B(x,16r)\ne\Xk$, gives
\[
\|u-h\|^2_{L^2(\Omega)}\le C_nr^2\int_\Omega|\nabla(u-h)|^2\,d\nu\le4C_nr^2\int_\Omega|\nabla u|^2\,d\nu .
\]
By the gradient bound of Lemma~\ref{lem:harmgrad}, it holds that
\[
\operatorname*{osc}_{B_Y(y,r)}h\ \le\ 2r\Bigl(\frac{C_n}{\mu(B(x,8r))}\int_\Omega|\nabla u|^2\,d\nu\Bigr)^{1/2}.
\]
Together with $\nu(B_Y(y,r))\le{d}_K\,\mu(B(x,r))$, this proves (ii) with $\lambda_K=56{d}_K$.

For (iii), choose a compact neighborhood $K_1$ of $K$ contained in
$\bigcup_a W_a$. Let $d_K$ be the degree bound on the finite charts $W_a$ covering $K_1$.  Choose a  sufficiently small \(r'_K\) such that (i) and (ii) apply uniformly to all balls centered at points  $y\in\varpi^{-1}(K)$. The fixed  dilation constant $r_K$ will be determined below. 

Set $R=56d_Kr$, and let $h$ be weakly harmonic on $B_Y(y,4R)$.
By \eqref{eq:Yrho}, we have inclusion of balls $Y_{8r}(y)\subset B_Y(y,R)$ and
$B_Y(y,r)\subset Y_{8r}(y)\cap\varpi^{-1}(B(x,4r))$.
Lemma~\ref{lem:harmgrad}, applied with $\rho=4r$, gives
\[
\operatorname*{ess\,sup}_{B_Y(y,r)}|\nabla h|^2
\le\frac{C_n}{\mu(B(x,8r))}
       \int_{B_Y(y,R)}|\nabla h|^2\,d\nu.
\]
Choose a cut-off function $\eta\in\Lip_c(B_Y(y,2R))$ with $0\le\eta\le1$, $\eta=1$ on
$B_Y(y,R)$ and $|\nabla\eta|\le2/R$. Testing the weak harmonic equation
with $\eta^2h$ and applying Cauchy--Schwarz yields Caccioppoli's inequality:
\[
\int_{B_Y(y,R)}|\nabla h|^2\,d\nu
\le4\int_{B_Y(y,2R)}|h|^2|\nabla\eta|^2\,d\nu
\le\frac{16}{R^2}\int_{B_Y(y,2R)}|h|^2\,d\nu.
\]
By the inclusion relation of balls \eqref{eq:Yrho} and volume doubling on the base, we obtain
\[
\nu(B_Y(y,2R))\le d_K\,\mu(B(x,2R))
\le C_K\,\mu(B(x,8r)).
\]
Here the radius ratio is $2R/(8r)=14d_K$, and $r_K'$ is chosen small enough
that the volume comparison and the local doubling estimates apply.
Combining these inequalities gives
\begin{equation}\label{eq:grad}
\operatorname*{ess\,sup}_{B_Y(y,r)}|\nabla h|
\le\frac{C_K}{r}
\left(\avint_{B_Y(y,2R)}|h|^2\,d\nu\right)^{1/2}.
\end{equation}
Finally, the local doubling and Poincaré inequalities established in (i) and (ii) give the standard mean value estimate
\begin{equation}\label{eq:meaninq}
\left(\avint_{B_Y(y,2R)}|h|^2\,d\nu\right)^{1/2}
\le\operatorname*{ess\,sup}_{B_Y(y,2R)}|h|
\le C_K\avint_{B_Y(y,4R)}|h|\,d\nu.
\end{equation}
We remark that the mean-value inequality above only uses the already proved parts
(i) and (ii). Since $4R=224d_Kr$, \eqref{eq:grad} and \eqref{eq:meaninq} prove (iii) with
$\lambda_K=224d_K$, after increasing $C_K$.
 
\end{proof}

\section{The global Bochner inequality and the RCD property}\label{sec:global}

In this section, we prove that $Y$ is $\BE(-1,2n)$ and also has Gaussian volume-growth. Hence $Y$ is $\RCD(-1,2n)$ by Honda-Sun's criteria \cite{HS25}. We first prove a local gradient bound of functions whose Laplacian is bounded, and this is proved by using the local Poisson regularity, supplied by
Proposition~\ref{prop:PIQL}.  We use the function spaces and operators introduced in
\S\ref{ss:function-spaces} and set $m=2n$ throughout this section.

\begin{lemma}\label{lem:local-poisson}
If $u\in D(\Delta_Y)$ and $u,\Delta_Yu\in L^\infty(Y)$, then $u$ has a locally Lipschitz
representative and $|\nabla u|\in L^\infty_{\mathrm{loc}}(Y)$.
\end{lemma}\begin{proof}
This is a local Poisson estimate \cite[Theorem~2.33]{HS25}, which is attributed to \cite[Theorem 3.1]{JKY}. As mentioned clearly in \cite[Theorem~2.33]{HS25}, to prove the desired lemma, it suffices to establish that $Y$ is a
$PI$ geodesic space with $QL$ property, which is our proposition \ref{prop:PIQL}. 
\end{proof}

\subsection{The global Bochner inequality}

We next use the Ricci bound on $\mathcal R$, Lemma \ref{lem:local-poisson} to prove a global Bochner inequality, which gives the $\BE(-1,2n)$ property of $Y$. The proof is similar to
\cite[Proposition~6.6 and the proof of
Theorem~6.1]{FGSW26b}.

\begin{proposition}\label{prop:global-BE}
The space $(Y,d_Y,\nu)$ satisfies $\BE(-1,m)$. More precisely, for every
$f\in D(\Delta_Y)$ with $\Delta_Yf\in W^{1,2}(Y)$ and every
$0\le\phi\in D(\Delta_Y)\cap L^\infty(Y)$ with $\Delta_Y\phi\in L^\infty(Y)$,
\begin{equation}\label{eq:global-BE}
 \frac12\int_Y\Delta_Y\phi\,|\nabla f|^2\,d\nu
 \ge\int_Y\phi\left(\frac{(\Delta_Yf)^2}{m}
       +\langle \nabla f,\nabla\Delta_Yf\rangle-|\nabla f|^2\right)d\nu.
\end{equation}
\end{proposition}
\begin{proof}
We first prove the Bochner type inequality for special $f$. Fix a function $a\in C_c^\infty(\mathcal R)$ and set $f=(2-\Delta_Y)^{-1}a$.
By the maximum principle, we obtain
\begin{equation}\label{eq:resolvent-core}
\|f\|_\infty\le\frac12\|a\|_\infty,\qquad
 \Delta_Yf=2f-a\in W^{1,2}(Y)\cap L^\infty(Y).
\end{equation}
Then Lemma~\ref{lem:local-poisson} implies $|\nabla f|\in L^\infty_{\mathrm{loc}}(Y)$.
On the smooth set $\mathcal R$, using $\Ric(g)>-g$ and Bochner formula, pointwise computation yield
\[
 \frac12\Delta_g|\nabla f|^2
 \ge |\Hess_gf|^2+\langle\nabla f,\nabla\Delta_Yf\rangle-|\nabla f|^2.
\]
Let $\rho\in\Lip_c(Y)$, and
$\zeta_j$ be the cut-offs of Lemma~\ref{lem:capacity} on a compact
neighborhood of $\Supp\rho$. Test the above weak differential inequality with $(\rho\zeta_j)^2$, integration by parts and Young's inequality
give
\begin{equation}\label{eq:core-hessian}
 \frac12\int_Y\rho^2|\Hess_gf|^2\,d\nu
 \le 4\int_Y|\nabla f|^2|\nabla\rho|^2\,d\nu
 +\int_Y\rho^2\bigl(|\nabla f||\nabla\Delta_Yf|+|\nabla f|^2\bigr)\,d\nu.
\end{equation}
Here we have used the integral involving $|\nabla\zeta_j|^2$ vanish because $\nabla f$  is locally bounded
and the cut-off energies of $\zeta_j$ tend to zero.

Fix $o\in\mathcal R$ and for any $R>>1$, take distance cut-offs $\rho_R$ satisfying
\begin{equation}\label{eq:direct-distance-cutoffs}
 \begin{gathered}
 0\le\rho_R\le1,\qquad \rho_R=1\ \text{on }B_Y(o,R),\\
 \Supp\rho_R\subset\overline{B_Y(o,2R)},\qquad |\nabla\rho_R|\le R^{-1}.
 \end{gathered}
\end{equation}
Since
$\nabla f,\nabla\Delta_Yf\in L^2(Y)$, the right-hand side of
\eqref{eq:core-hessian} is bounded uniformly in $R\ge1$. Letting $R\to\infty$
therefore gives $\Hess_gf\in L^2(\mathcal R)$.

 Now it is standard to give a global gradient bound of $q:=|\nabla f|$, which we only sketch. 
The Hessian estimate of $\Hess_gf$ implies that  
$q,\in W^{1,2}(Y)$.
Using equation $\Delta_Yf=2f-a$,  Bochner's formula and Kato's inequality yield that

\[
 -\int_Y\langle\nabla q,\nabla\psi\rangle\,d\nu
 \ge\int_Y(q-|\nabla a|)\psi\,d\nu,
 \qquad 0\le\psi\in W^{1,2}(Y).
\]
Set $M=\|\nabla a\|_\infty$ and use $k=(q-M)_+\in W^{1,2}(Y)$ as test function.
Since $q-|\nabla a|\ge k$ on $\{k>0\}$, this yields
\[
 \int_Y|\nabla k|^2\,d\nu+\int_Yk^2\,d\nu\le0.
\]
This is a contradiction, therefore $|\nabla f|\le M$ on $Y$.

We can now prove the global Bochner inequality as in
\cite[Section~6.2]{FGSW26b}. Set $G=|\nabla f|^2$, then 
\[
 \|G\|_2\le M\|\nabla f\|_2,\qquad
 \|\nabla G\|_2\le2M\|\Hess_gf\|_2.
\]By the $L^2$ Hessian bound of Lemma~\ref{lem:capacity} , we obtain $G\in W^{1,2}(Y)$. Moreover,
\[
 H:=\frac{(\Delta_Yf)^2}{m}
       +\langle\nabla f,\nabla\Delta_Yf\rangle-G\in L^2(Y),
\]
because $\Delta_Yf\in L^2\cap L^\infty$ and $\nabla f$ is bounded.
Pointwise computation gives
\[
 -\frac12\int_Y\langle\nabla G,\nabla\psi\rangle\,d\nu
 \ge\int_YH\psi\,d\nu,
 \qquad 0\le\psi\in C_c^\infty(\mathcal R).
\]
Both sides are continuous in the $W^{1,2}(Y)$ norm of $\psi$, so the same density
argument extends this inequality to every nonnegative $\phi\in W^{1,2}(Y)$.
Since
$G\in W^{1,2}(Y)$ and $\phi\in D(\Delta_Y)$, the definition of the Laplacian gives
\[
 -\int_Y\langle\nabla G,\nabla\phi\rangle\,d\nu
 =\int_YG\Delta_Y\phi\,d\nu.
\]
This proves \eqref{eq:global-BE} for $f=(2-\Delta_Y)^{-1}a$.

Finally, we prove the general case. Let $f\in D(\Delta_Y)$ with $\Delta_Yf\in W^{1,2}(Y)$.
Then $a=(2-\Delta_Y)f\in W^{1,2}(Y)$. By Lemma~\ref{lem:capacity}, choose
$a_j\in C_c^\infty(\mathcal R)$ converging to $a$ in $W^{1,2}(Y)$, and put
$f_j=(2-\Delta_Y)^{-1}a_j$. Spectral calculus and
$\Delta_Yf_j=2f_j-a_j$ give
\[
 f_j\longrightarrow f\quad\text{in }W^{1,2}(Y),\qquad
 \Delta_Yf_j\longrightarrow\Delta_Yf\quad\text{in }W^{1,2}(Y).
\]
Hence $|\nabla f_j|^2$, $(\Delta_Yf_j)^2$ and
$\langle\nabla f_j,\nabla\Delta_Yf_j\rangle$ converge to the corresponding
expressions for $f$ in $L^1(Y)$. Since $\phi$ and $\Delta_Y\phi$ are bounded,
we may pass the inequality \eqref{eq:global-BE} for $f_j$ to the same inequality for $f$ . This proves the proposition.
\end{proof}

\subsection{Volume growth}

Finally, we prove the Gaussian volume growth bound, which is the last ingredient to show that $Y$ is $\RCD(-1,2n)$. The proof adapts the Cheng--Yau gradient estimate \cite{ChengYau}.

\begin{lemma}\label{lem:elliptic-growth}
There are $o\in Y$ and $C>1$ such that
\begin{equation}\label{eq:direct-volume-growth}
 \nu(B_Y(o,R))\le C e^{CR},\qquad R>0.
\end{equation}
In particular, $Y$ satisfies the Gaussian volume-growth condition.
\end{lemma}

\begin{proof}
Choose $0\ne f\in C_c^\infty(\mathcal R)$ with $f\ge0$, and let
$u=(2-\Delta_Y)^{-1}f$. Then we have proved in Proposition \ref{prop:global-BE} that
\begin{equation}\label{eq:elliptic-solution}
 0\le u\le\tfrac12\|f\|_\infty,\qquad
 |\nabla u|\leq \|\nabla f\|_{\infty}<+\infty.
\end{equation}
 In particular,
$|\nabla u|\in L^{2p}(Y)$ for every $p\ge1$.

Now we move to the gradient bound of $\log u$. 
Fix $\varepsilon>0$ and put
\[
 u_\varepsilon=u+\varepsilon,\qquad
 v=\log u_\varepsilon,\qquad w=|\nabla v|^2,
 \qquad \mathcal L=\Delta_Y+2\langle \nabla v,\nabla(\cdot)\rangle.
\]
On $\mathcal R\setminus\Supp f$, if we set $a=2u/u_\varepsilon$, then pointwise computation
gives
\begin{equation}\label{eq:elliptic-log-bochner}
 \mathcal Lw\ge\frac2m(\frac{2u}{u_\varepsilon}-w)^2-2w
       +\frac{4\varepsilon}{u_\varepsilon}w
 \ge\frac2m(\frac{2u}{u_\varepsilon}-w)^2-2w.
\end{equation}
For fixed $\varepsilon$, we have $w\in W^{1,2}_{\mathrm{loc}}(Y)\cap
L^\infty_{\mathrm{loc}}(Y)$, because $u_\varepsilon\ge\varepsilon$ and
$\Hess_gu\in L^2$. So 
\eqref{eq:elliptic-log-bochner} holds weakly across the singular set $\mathcal S$.

Choose a compact neighborhood $K\Subset\mathcal R$ of $\Supp f$ and fix
\[
 A>\max\left\{4,8m,\sup_K|\nabla\log u|^2\right\}.
\]
This constant $A$ is independent of $\varepsilon$, and $h=(w-A)_+$ vanishes near
$\Supp f$. On $\{w>A\}$, the right hand side of \eqref{eq:elliptic-log-bochner}
is at least $w^2/(4m)$, and hence 
\[
 \mathcal Lh\ge \frac1{4m}wh\quad\text{on }Y.
\]

Take $p=1+1/(32m)$, and test this inequality \eqref{eq:elliptic-log-bochner} with
$\rho_R^2h^{p-1}u_\varepsilon^{2p}$ and integration by part  
then yields
\begin{equation}\label{eq:elliptic-weighted-test}
 \begin{split}
 (c-2(p-1))\int_Y\rho_R^2wh^pu_\varepsilon^{2p}\,d\nu
 &\le\frac2{p-1}\int_Y|\nabla\rho_R|^2h^pu_\varepsilon^{2p}\,d\nu\\
 &\le\frac{2}{(p-1)R^2}\int_Y|\nabla u|^{2p}\,d\nu.
 \end{split}
\end{equation}
The second inequality of \eqref{eq:elliptic-weighted-test} follows from
$h^pu_\varepsilon^{2p}\le|\nabla u|^{2p}$. Since $\frac1{4m}-2(p-1)>0$, letting
$R\to\infty$ proves $h=0$, hence $|\nabla\log(u+\varepsilon)|\le\sqrt A$.
So  for any fixed $o\in\mathcal R$, we obtain
\[
 u(y)+\varepsilon\ge(u(o)+\varepsilon)e^{-\sqrt A\,d_Y(o,y)},\qquad y\in Y.
\]
Letting $\varepsilon\downarrow0$ and integrating over $B_Y(o,R)$, we obtain
\[
 \nu(B_Y(o,R))
 \le\frac{e^{\sqrt A R}}{u(o)}\int_Yu\,d\nu
 \le\frac{\int_Yf\,d\nu}{2u(o)}e^{\sqrt A R}.
\]
This proves \eqref{eq:direct-volume-growth}.
\end{proof}

\subsection{Proof of Theorem~\ref{thm:B}}

The space $(Y,d_Y,\nu)$ is a complete proper length space by
Lemma~\ref{lem:covergeometry}. Its Cheeger energy is quadratic and it satisfies the
Sobolev-to-Lipschitz property by Lemma~\ref{lem:capacity}.
Proposition~\ref{prop:global-BE} gives $Y$ is $\BE(-1,2n)$, and
Lemma~\ref{lem:elliptic-growth} gives $Y$ has exponential volume growth. The criteria of Honda-Sun \cite[Definition 2.12]{HS25} therefore shows that $(Y,d_Y,\nu)$ is $\RCD(-1,2n)$. Item $(1)$ is proved. For item $(2)$,
the identification of the metric and analytic topologies is proved in
Lemmas~\ref{lem:metrican}. For item $(3)$, the extension of the deck action $\Gamma$ on $Y$
and its properness with finite stabilizers is proved in ~\ref{lem:covergeometry}.\qed

\part{Virtual nilpotence}\label{part:three}

In this section, we prove Theorem \ref{thm:C}, by using the complete $\RCD$
space constructed in Theorem \ref{thm:B} induced by the group $\Gamma$ want to study. The proof follows the argument of \cite{FGSW26a} by producing a short generators along a sequence of $\RCD$ space with non-negative Ricci curvature and a Margulis lemma \cite{JS23}.
\section{Short generators and the Margulis lemma}\label{sec:margulis}

Assume that $-(K_X+\Delta)$ is nef and fix a K\"ahler form $\theta_0$ in an ample class. For $s>0$, the
class $s[\theta_0]-c_1(K_X+\Delta)$ is ample, and we fix a smooth K\"ahler form $\xi_s$ in this cohomology class. Let $\omega_s$ be the current by solving equation \eqref{eq:KE} for $\theta=s\theta_0$ and $\xi=\xi_s$, so that
$$[\omega_s]=s[\theta_0],\qquad \Ric(\omega_s)=-\omega_s+\xi_s\ge-\omega_s \quad \textnormal{on}\quad \Xo.$$ The orbifold fundamental group $\Gamma:=\Gamma(X,\Delta)$ has a finite generating set
represented by smooth loops $\ell_1,\dots,\ell_k$ in a compact subset of $\Xo$.

\begin{lemma}\label{lem:short}
For the metrics $\omega_s$, $0<s\le1$, there are a common basepoint $x_s\in\Xo$ and generators of
$\Gamma$ represented by loops $\ell_{i,s}$ at $x_s$ with
\[
\sum_i\operatorname{length}_{\omega_s}(\ell_{i,s})^2\le Cs .
\]
\end{lemma}

\begin{proof}
This is the local segment argument underlying
\cite[Proposition B.1]{FGSW26a}, which extends the result of Demailly-Peternell-Schneider in the smooth case. 
Since $[\omega_s]=s[\theta_0]$ and $\omega_s$ is a positive current,
\begin{equation}\label{eq:trace-mass}
 \int_{\Xo}\omega_s\wedge\theta_0^{n-1}
 \le \int_X\omega_s\wedge\theta_0^{n-1}
 =s\int_X\theta_0^n.
\end{equation}
Fix a compact set $A$ containing $\ell_i, 1\leq i\leq k$. Combining this inequality with the segment argument of \cite[Proposition B.1]{FGSW26a} gives a basepoint $x_s\in A$ and loops $\ell_{i,s}\in X^\circ$ such that
\[
\sum_i\operatorname{length}_{\omega_s}(\ell_{i,s})^2\le Cs,
\]
for some $C$ independent of $s$.
\end{proof}

\begin{lemma}\label{lem:short-group}
For every $K\ge0$ and $M>1$, there is $\epsilon(K,M)>0$ with the
following property. Let $G$ act by measure-preserving isometries
on a proper $\RCD(-K,M)$ space $(Z,d_Z,\mathfrak m)$. Suppose
that some $z\in Z$ satisfies
\[
 \operatorname{Stab}_G(z)=\{e\},\qquad
 \delta:=\inf_{g\ne e}d_Z(z,gz)>0.
\]
If $G$ has a finite symmetric generating set $\Sigma$ containing
the identity such that
\[
 d_Z(z,sz)<\epsilon(K,M)\qquad(s\in\Sigma),
\]
then $G$ is virtually nilpotent.
\end{lemma}

\begin{proof}
Since different elements $g,h\in G$ acts on $Z$ by isometry, one has
\[
 d_Z(gz,hz)=d_Z(z,g^{-1}hz)\ge\delta.
\]
Thus the orbit of $z$ has no accumulation point, and the the set 
\[
 A:=\{g\in G:d_Z(z,gz)<2\}
\]
is finite. It is also clear that $e\in A=A^{-1}$.

Let $V_{-K,M}(r)$ be the volume of a ball of radius $r$ in the simply connected manifold with constant curvature $-K$ and dimension $M$.  Choose a maximal $1$-separated family
$y_1,\ldots,y_j\in Gz\cap B_4(z)$. The balls $B_{1/2}(y_i)$
are pairwise disjoint and lie in $B_{9/2}(z)$, whereas
$B_{9/2}(z)\subset B_9(y_i)$. Bishop--Gromov  volume comparison 
therefore gives
\[
 \mathfrak m(B_{1/2}(y_i))
 \ge\frac{V_{-K,M}(1/2)}{V_{-K,M}(9)}\mathfrak m(B_9(y_i))
 \ge\Lambda^{-1}\mathfrak m(B_{9/2}(z)).
\]
Summing over the disjoint
balls shows that $j\le\Lambda\le k_0:=\max\{2,\frac{V_{-K,M}(9)}{V_{-K,M}(1/2)}\}.$

Write $y_i=g_i z$. For every $h\in A^2$, it holds that $d_Z(z,hz)<4$.
By maximality of the choosen set $y_1,\cdots,y_j$, one has $d_Z(hz,g_i z)<1$ for some $i$, and hence
$g_i^{-1}h\in A$. It follows that
\begin{equation}\label{eq:doubling}
A^2\subset\bigcup_{i=1}^j g_i A,
 \qquad |A^2|\le k_0|A|.
\end{equation}
By \cite[Corollary 11.2]{BGT12}, there is an integer $k=k(k_0)\ge1$
such that a finite set with the doubling bound \eqref{eq:doubling}, containing $\Sigma^k$,
forces the group generated by $\Sigma$ to be virtually nilpotent.
Set $\epsilon(K,M)=1/k$. For $s_1,\ldots,s_k\in\Sigma$,
the triangle inequality yield
\[
 d_Z(z,s_1\cdots s_kz)
 \le\sum_{i=1}^k d_Z(z,s_i z)
 <k\epsilon(K,M)=1<2.
\]
Thus $\Sigma^k\subset A$, and \cite[Corollary 11.2]{BGT12} implies that $G$ is virtually nilpotent.
\end{proof}

\begin{proof}[Proof of Theorem~\ref{thm:C}]
Let $C$ be the constant in Lemma~\ref{lem:short}, and set
$\varepsilon_n=\epsilon(1,2n)$, with $\epsilon$ as in
Lemma~\ref{lem:short-group}. Choose $s\in(0,1]$ so small that
\[\sqrt{Cs}<\varepsilon_n.
\]
We apply Lemma~\ref{lem:short-group} to the completed cover for this fixed $s$.

By Theorem~\ref{thm:B} and Lemma~\ref{lem:covergeometry}, the metric completion
$(Y_s,d_s,\nu_s)$ is a proper $\RCD(-1,2n)$ space, and $\Gamma$
acts properly on it by measure-preserving isometries. Fix a basepoint $x_s\in\Xo$ and loops
$\ell_{1,s},\ldots,\ell_{k,s}$ supplied by Lemma~\ref{lem:short}.
Let  $y_s\in\XG$  be a lift of $x_s$. Since the covering is
unbranched over $\Xo$, its deck action of $\Gamma$ is free at $y_s$, so
$\operatorname{Stab}_{\Gamma}(y_s)=\{e\}$. Properness of the action implies that
\[
 F_s:=\{\gamma\in\Gamma\setminus\{e\}:
                         d_s(y_s,\gamma y_s)\le1\}
\]
is finite. Therefore, the separation hypothesis of
Lemma~\ref{lem:short-group} follows from
\[
 \delta_s:=\min\bigl(\{1\}\cup
               \{d_s(y_s,\gamma y_s):\gamma\in F_s\}\bigr)>0,
 \qquad
 \inf_{\gamma\ne e}d_s(y_s,\gamma y_s)\ge\delta_s.
\]

Let $\gamma_{i,s}\in\Gamma$ be the deck transformation determined
by lifting $\ell_{i,s}$ from $y_s$. The lifted curve is a path from
$y_s$ to $\gamma_{i,s}y_s$, of the same length as $\ell_{i,s}$.
Consequently,
\[
 d_s(y_s,\gamma_{i,s}y_s)
 \le\operatorname{length}_{\omega_s}(\ell_{i,s})
 \le\sqrt{Cs}<\varepsilon_n.
\]
The elements $\gamma_{i,s}$ generate $\Gamma$. Moreover,
$d_s(y_s,\gamma_{i,s}^{-1}y_s)
=d_s(y_s,\gamma_{i,s}y_s)$, so the finite symmetric generating set
\[
 S_s=\{e,\gamma_{1,s}^{\pm1},\ldots,\gamma_{k,s}^{\pm1}\}
\]
satisfies the same displacement bound. All hypotheses of
Lemma~\ref{lem:short-group} now hold for sufficiently small $s$. It follows that $\Gamma(X,\Delta)$ has a nilpotent subgroup
of finite index, as claimed.
\end{proof}
\bigskip
\noindent\textbf{Acknowledgements.}
The authors thank Professor Ya Deng and Professor Gaobr Sz\'ekelyhidi  for their interest in our previous work \cite{FGSW26b} on
the fundamental groups of klt Calabi--Yau varieties and for suggesting the study of orbifold fundamental groups of log Calabi--Yau spaces. The authors also thank Professor Deng Ya for pointing out that virtual
nilpotence is sharp in this setting. 

\bigskip

\noindent\textbf{Declaration of AI use:} All mathematical ideas and arguments are due to the authors, except for the proof of Proposition \ref{prop:distance}, which was obtained by AI to replace and simplify the earlier version. AI tools were also used for exposition, verification, and literature searching.

\end{document}